\documentclass[letterpaper,reqno]{amsart}
\usepackage[T1]{fontenc}
\usepackage{lmodern,amsmath,amssymb,amsthm,mathtools,booktabs,array,microtype,float}
\usepackage[margin=1in]{geometry}
\usepackage[hidelinks]{hyperref}
\hypersetup{pdftitle={Prescribed sums at the sharp threshold in the prime affine plane},pdfauthor={Mingchang Liu}}
\numberwithin{equation}{section}
\newtheorem{theorem}{Theorem}[section]
\newtheorem{lemma}[theorem]{Lemma}
\newtheorem{proposition}[theorem]{Proposition}
\newtheorem{corollary}[theorem]{Corollary}
\theoremstyle{definition}

\theoremstyle{remark}

\newcommand{\F}{\mathbb F}
\newcommand{\Fp}{\mathbb F_p}

\DeclareMathOperator{\rank}{rank}
\title[Prescribed sums in the prime affine plane]{Prescribed sums at the sharp threshold\\ in the prime affine plane}
\author{Mingchang Liu}
\address{College of Computing, Georgia Institute of Technology, Atlanta, Georgia, USA}
\email{michael.liu2@gatech.edu}
\date{}

\begin{document}
\raggedbottom
\begin{abstract}
Let \(p=2h+1\) be an odd prime. Suppose a sequence in \(\mathbb F_p^2\) has \(N\) terms, at most \(h\) at each point and at least \(3h\) outside every line. If \(N\ge3p-2\), every vector is a sum of \(k\) distinct occurrences for each \(p-1\le k\le N-p+1\). At \(N=3p-3\), the \(p\)-term sums miss at most two vectors. Any omission forces the support onto two parallel lines. Exactly two omissions characterize the \(h\)-fold repeated \(3\times2\) rectangle up to affine equivalence. Under the point bound alone, we classify the sequences of \(3p-3\) terms with no \(p\)-term zero sum and recover rank-two Property D. The proof uses quartic interpolation and finite computations.
\end{abstract}
\maketitle

\section{Introduction}
Let \(p=2h+1\) be an odd prime. Put \(h\) copies of each point of the rectangle \(\{-1,0,1\}\times\{0,1\}\) in \(\Fp^2\). A sum of \(p\) terms with second coordinate zero must come from a single row. The abscissas in each row sum to zero. The first coordinate is therefore the negative sum of the \(h-1\) omitted abscissas. These sums fill \([1-h,h-1]\), so the missing targets on the horizontal axis are \((h,0)\) and \((-h,0)\). Zero itself occurs. Translating the rectangle by \(v\) leaves every \(p\)-term sum unchanged, since \(pv=0\).

Write \(\Sigma_k(S)\) for all sums of \(k\) distinct occurrences in \(S\). The \emph{height} of \(S\) is its largest point multiplicity. Line counts include repetitions. When can \(\Sigma_p(S)\) miss two vectors under the same multiplicity bounds?

\begin{theorem}\label{thm:boundary}
Suppose \(S\) has \(6h=3p-3\) terms in \(\Fp^2\), height at most \(h\) and at most \(3h\) terms on each affine line. Unless two parallel lines cover \(S\),
\[
         \Sigma_k(S)=\Fp^2 \qquad (p\le k\le 2p-3).
\]
If two parallel lines cover \(S\), the same holds for every even \(k\) in this interval. Moreover,
\(\lvert\Sigma_p(S)\rvert\ge p^2-2\), with equality precisely for affine images of the repeated rectangle above.
\end{theorem}

Section~\ref{sec:rows} identifies the missing vectors even when there is only one. The rectangle misses targets at every odd length in the theorem. For \(k=p+2r\), \(0\le r<h\), ordinate \(r\) forces row counts \(r,p+r\) in some order. Taking \(r\) terms in one row and omitting \(h-1-r\) in the other again misses both abscissas \(\pm h\).

With \(3h\) terms still required outside every line, one additional term gives full coverage.

\begin{theorem}\label{thm:coverage}
Let \(S\) have \(N\ge 6h+1=3p-2\) terms in \(\Fp^2\), height at most \(h\) and at least \(3h\) terms outside each affine line. Then
\[
             \Sigma_k(S)=\Fp^2 \qquad (p-1\le k\le N-p+1).
\]
\end{theorem}

For \(p\ge5\) both bounds and both endpoints are sharp (Appendix~\ref{sec:endpoint}). For zero the line bound drops out.

\begin{corollary}\label{cor:height}
Let \(S\) have at least \(3p-3\) terms in \(\Fp^2\) and height at most \(h\). Then \(0\notin\Sigma_p(S)\) if and only if \(S\) consists of two parallel rows of \(3h\) terms each, of one of the following forms.
\begin{itemize}
\item If \(p\equiv1\pmod4\), each row has multiplicities \((h/2,h,h,h/2)\) on a four-term arithmetic progression. The two nonzero steps may differ.
\item If \(p=7\), each row consists of three copies of an affine image of \(\{0,1,3\}\).
\end{itemize}
No other odd prime admits an exception.
\end{corollary}

Thus a sequence of length at least \(3p-2\) avoiding a \(p\)-term zero sum has height at least \((p+1)/2\). This suffices for Gao's conjecture~\cite[Conjecture~0.2]{gao} in rank two. Write \(C_n=\mathbb Z/n\mathbb Z\).

\begin{corollary}[Rank-two Property D]\label{thm:property-d}
For every \(n\ge2\), a sequence of \(4n-4\) terms in \(C_n^2\) without an \(n\)-term zero sum consists of four distinct points repeated \(n-1\) times each.
\end{corollary}

\subsection*{Relation to earlier work}
By Reiher's proof of Kemnitz's conjecture~\cite{kemnitz}, \(4n-3\) terms in \(C_n^2\) force an \(n\)-term zero sum. Property D was known for products of primes up to seven~\cite{gao,sury} and all sufficiently large primes~\cite[Theorem~1]{sp}. Its analogue in rank at least four fails for even moduli other than powers of two~\cite{wangzeng}.

The first version~\cite{vone} proved rank-two Property D without enumeration. Its prescribed-sum theorem treated \(p\ge5\), \(N=4p-4\) and \(k=p\), with at most \(h\) copies of each point, \(5h\) terms on a line and \(7h\) on a union of two lines. Here we determine the threshold for a whole interval of lengths and describe the obstructions one term below it. Appendix~\ref{sec:two} gives sharp bounds for sequences of height at most two.

Schlage-Puchta's covering lemma~\cite[Lemma~2]{sp}, following Alon and Dubiner~\cite{alondubiner}, treats one length under stronger distribution hypotheses. Under the hypotheses of Theorem~\ref{thm:boundary}, Grynkiewicz's setpartition theorem~\cite[Theorem~1.1]{gryn} gives \(6h-p+1=2p-2\) targets at length \(p\), compared with \(p^2-2\) here. Indeed, a nontrivial proper stabilizer has cyclic quotient, and the alternative leaves at most \(p-2\) terms outside a line.

\subsection*{The proof}
On two parallel lines we can read off the missing vectors row by row. For \(p\ge11\), after treating sequences concentrated near two lines, we partition the \(6h\) terms into \(h\) blocks of six. A pair from each block gives \(2h=p-1\) terms. To reach \(p\), which block should supply a triple?

A nonzero coefficient in a product of \(h\) binary quartics, one from each block, certifies coverage. Pairs and four-element subsets give the same space of quartics by complementation. When this space has dimension below three, we have just five types of blocks to consider. Triples always supply at least three dimensions. The key is that complementary triples have opposite sums after centering. The map \((x,y)\mapsto(x^2,xy,y^2)\) reduces quartic interpolation to quadratic interpolation on a cone. Section~\ref{sec:finish} shows how to choose one triple block for odd lengths and two for even lengths.

Appendix~\ref{sec:endpoint} proves the two outer lengths of Theorem~\ref{thm:coverage}. The computations check local configurations and identities for \(p\ge11\) and treat \(p=5,7\) directly. Program paths are relative to \href{https://github.com/michaeliu4/property-d-verification/tree/b43d3fb2e334c3cc76051ad25069b6119d610da5/anc/verify}{\texttt{anc/verify} on GitHub}.

\section{The missing vectors on two rows}\label{sec:rows}

Suppose two parallel lines cover \(S\) in Theorem~\ref{thm:boundary}. Each contains exactly \(3h\) terms. Put the lines at \(y=0,1\) and write \(A_0,A_1\) for the abscissa sequences. For a sequence \(A\) in \(\Fp\), put \(H(A)=\Fp\setminus\Sigma_p(A)\). We claim that
\begin{equation}\label{eq:holes}
 \Fp^2\setminus\Sigma_p(S)=\{(x,0):x\in H(A_0)\cap H(A_1)\}.
\end{equation}
Indeed, list equal terms together in each row and deal cyclically into \(h\) triples. A run has length at most \(h\), so each triple has distinct entries. Taking one or two terms from each gives three choices of sum per triple. Thus all counts in \([h,2h]\) give every abscissa by Cauchy--Davenport~\cite{davenport},
\begin{equation}\label{eq:red-cd}
 |A_1+\cdots+A_t|\ge\min\{p,1+\textstyle\sum_i(|A_i|-1)\}
 \qquad(\varnothing\ne A_i\subseteq\Fp).
\end{equation}
For \(1\le j\le p-1\) the larger of \(j,p-j\) lies in this interval. This fills ordinate \(j\). Ordinate zero requires a single row, proving~\eqref{eq:holes}.

\begin{proposition}\label{prop:rows}
If \(A\) has \(3h\) terms in \(\Fp\) and height at most \(h\), then \(|H(A)|\le2\). Every nonfull row is an affine image \(x\mapsto dx+c\), \(d\ne0\), of a row in the table. The entries are multiplicities at consecutive residues starting at zero. Unlisted multiplicities are zero.
\begin{center}
\begin{tabular}{@{}llll@{}}
\toprule
Prime & Multiplicities & Parameter & \(H(A)\)\\
\midrule
All & \((h,h,h)\) && \(\{-h,h\}\)\\
\(p\ge5\) & \((h-b,h,h,b)\) & \(1\le b<h\) & \(\{2b-h\}\)\\
\(p\ge5\) & \((h,h,h-1,1)\) && \(\{h+1\}\)\\
\(p\ge5\) & \((h,h-1,h,1)\) && \(\{h+2\}\)\\
\(p=7\) & \((3,3,1,0,0,2)\) && \(\{4\}\)\\
\(p=7\) & \((3,3,0,3)\) && \(\{0\}\)\\
\bottomrule
\end{tabular}
\end{center}
The missing sets transform by \(H(dA+c)=dH(A)\), since \(pc=0\).
\end{proposition}

\begin{proof}
Let \(s\) be the sum of the row. If \(t\in H(A)\), no \(h-1\) omissions sum to \(s-t\). Choosing one term from each of any \(h-1\) dealt triples gives at least \(2h-1=p-2\) sums by~\eqref{eq:red-cd}. For \(p=3,5,7\), the program \texttt{boundary/check\_rows.py} checks the table and its affine images against all \(p\)-term sums for the \(1,45,1918\) allowed vectors, respectively.

Now \(p\ge11\), so \(h\ge5\). Join two triples if their sumset has size at least six. Two disjoint edges would give all residues on choosing one from each of \(h-1\) triples including these four, since \(1+2\cdot5+2(h-5)=p\). 
Two nonadjacent triples \(U,V\) are progressions of the same step up to sign. Indeed, let \(r(s)\) count representations of \(s\) and \(d_U(x)\) count ordered differences \(x\) in \(U\). Nine representations on five values give at least four unordered collisions, so
\[
  4\le\sum_s\binom{r(s)}2=\tfrac12\sum_{x\ne0}d_U(x)d_V(x).
\]
A nonprogression has \(d_U(x)\le1\) for \(x\ne0\), giving at most three. A progression of step \(d\) has multiplicity two at \(\pm d\) and one at \(\pm2d\). For distinct steps \(d,e\) up to sign, four collisions require \(d=\pm2e\) and \(e=\pm2d\), impossible here.

Pairwise intersecting edges share a vertex or form a triangle. In a triangle, a fourth triple would be nonadjacent to all three and give them the same step, contradicting adjacency. Thus all but at most one triple have a common step, which we scale to one.

If all triples have step one, let \(c_i\) be their centers and \(C=\sum c_i\). Leaving out triple \(i\) gives an interval of radius \(h-1\) about \(C-c_i\). Thus \(s-t=C-c_i\pm h\) for every \(i\). The centers occupy at most two consecutive sites since \(2h=-1\) in \(\Fp\). One center gives \((h,h,h)\). If \(h-b\) triples have the first center and \(b\) the next, the multiplicities are \((h-b,h,h,b)\).

Otherwise write \(T\) for the exceptional triple and \(C\) for the sum of the regular centers. Leaving out regular triple \(i\) gives
\[
                    T+[-h+2,h-2]+C-c_i.
\]
Since \([-h+2,h-2]\) has \(p-4\) residues, the missing value confines \(T\) to a translate of its four-site complement. It contains both ends \(a,a+3\), since its step is not one. The two end translates already fill \([a-h+2,a+h+1]\), so \(s-t=a+h+2+C-c_i\) for all regular \(i\). Translate their common center to zero. Leaving out \(T\) now shows \(a+h+2=\pm h\). Thus \(a=-1\) or \(-2\). Reflecting if necessary gives \(T=\{-1,0,2\}\) or \(\{-1,1,2\}\), the third and fourth forms.

Place the four sites at \(-1,0,1,2\) with counts \(n_0,\ldots,n_3\). In each of the first four forms the \(h-1\) omissions give the integer interval
\[
 \big[-\min(n_0,h-1),\ h-1+\min(n_3,h-1)\big].
\]
Indeed, move from the first \(h-1\) sorted indices to the last \(h-1\), advancing one index at a time from the right. Each step changes the sum by at most one. Subtracting this interval from \(s\) gives the stated missing values.
\end{proof}

In~\eqref{eq:holes} the rows must be compared on the same scale. Two common missing values force repeated progressions with \(\{\pm hd_0\}=\{\pm hd_1\}\). Their steps agree up to sign, and a shear aligns their centers. This proves the equality assertion of Theorem~\ref{thm:boundary} once the case away from two rows is proved.

In particular, every nonfull row has height \(h\). The lower bound also follows from~\cite[Theorem~1.2]{govv}, which gives periodicity below height \(h\). Savchev and Chen~\cite[Theorem~5]{long} classify rows avoiding a \(p\)-term zero sum from length \(3h+1\) onwards. Their examples~\cite[Proposition~4(c)]{long} include the four-site pattern of Corollary~\ref{cor:height} at \(3h\). Here we prove necessity at that length, with a separate exception at seven.
\section{From the boundary to zero sums}\label{sec:applications}

Write \(\sigma(T)\) for the sum of \(T\) and say \(T\) covers \(k\) if \(\Sigma_k(T)=\Fp^2\).
Let $S$ satisfy the hypotheses of Theorem~\ref{thm:coverage}, with
$p=2h+1$. 

\begin{lemma}[Deletion and padding]\label{lem:red-delete}
The sequence $S$ has a subsequence of every size $m\in[6h,N]$
with the same height and outside-line bounds. Coverage of lengths
$[a,b]$ in any subsequence $T$ extends to $[a,b+|S|-|T|]$ in $S$.
Moreover, $\Sigma_{|T|-j}(T)=\sigma(T)-\Sigma_j(T)$.
\end{lemma}
\begin{proof}
At size $m>6h$, call a line saturated if its mass is $m-3h$.
Three saturated lines have union mass at least $3(m-3h)-3h>m$,
using the point bound at their intersections. Thus there are at most
two. If two exist, their intersection has mass at least $m-6h>0$.
Delete one occurrence at this intersection, on the sole saturated line if there is just one, or anywhere if there is none.
Nonsaturated lines already have mass at most $m-3h-1$, so iteration
preserves both bounds. For padding, fix any $t$ unused occurrences
and translate the target, obtaining lengths $[a+t,b+t]$ for
$0\le t\le|S|-|T|$. Complementation gives the last identity.
\end{proof}

\begin{proof}[Proof of Theorem~\ref{thm:coverage}]
Retain \(6h\) terms by Lemma~\ref{lem:red-delete}. If they lie on two parallel lines, each row has \(3h\) terms. Lemma~\ref{lem:red-rows} below gives every even length from \(2h\) to \(4h\). Adjoining one unused term supplies the odd lengths. Otherwise Theorem~\ref{thm:boundary} gives \([p,2p-3]\). Padding in either case gives \([p,N-p]\).

For \(p-1\), retain \(6h+1\) terms instead. Proposition~\ref{prop:endpoint} proves coverage at this length. Complementation in \(S\) gives \(N-p+1\).
\end{proof}

\begin{proof}[Proof of Corollary~\ref{cor:height}]
If a line has \(3h+1\) terms, put it at ordinate zero and deal that many terms into \(h\) classes as in Section~\ref{sec:rows}. Omit one from each class. By~\eqref{eq:red-cd} the omitted abscissas attain at least \(\min(p,1+3h+1-h)=p\) sums, including the total. The remaining \(p\) points sum to zero.

Thus each line has at most \(3h\) terms. Theorem~\ref{thm:coverage} rules out \(N>6h\). Theorem~\ref{thm:boundary} forces two parallel rows at \(N=6h\). Now \(0\) must be missing in both rows by~\eqref{eq:holes}. In the table in Proposition~\ref{prop:rows}, only the second pattern with \(2b=h\) and the last pattern at \(p=7\) miss zero. The same test proves sufficiency.
\end{proof}

This answers the multiplicity question~\cite[Open Problems~1.2(C1)]{ghst} for \(C_p^2\) already at \(3p-2\) terms, or \(3p-3\) if \(p\equiv3\pmod4\) and \(p\ne7\). Compare the short-zero-sum alternative in~\cite[Theorem~3.1(2)]{schmidzhuang}, following~\cite{savchevchen}.

\begin{proof}[Proof of Corollary~\ref{thm:property-d}]
Write \(s(G)\) and \(\eta(G)\) for the thresholds forcing a zero sum of exactly \(\exp(G)\) terms and a nonempty zero sum of at most \(\exp(G)\) terms, respectively. Property C asserts that sequences of length \(\eta(G)-1\) avoiding the latter sums are \((\exp(G)-1)\)-fold repetitions.

For every prime \(p\), each minimal zero-sum sequence of length \(2p-1\) in \(C_p^2\) has a term of multiplicity \(p-1\) (Property B)~\cite{reiherB}. Hence \(C_p^2\) has Property C by~\cite[\S11, item~1]{reiherB} and~\cite[Theorem~10.7]{gg1999}. For odd \(p\), \(4p-4=\eta(C_p^2)+p-2\)~\cite[Theorem~2.4]{ggs}. By Property C and~\cite[Lemma~3.1]{ggs}, a sequence of this length without a \(p\)-term zero sum is a \((p-1)\)-fold repetition if its height is at least \((p-1)/2\). Corollary~\ref{cor:height} gives the stronger bound \((p+1)/2\). At \(p=2\) any repetition gives a zero sum.

By~\cite{kemnitz}, \(s(C_k^2)=4k-3\) for \(k\ge2\), so the ratios \((s(C_k^2)-1)/(k-1)\) all equal four. Thus~\cite[Theorem~3.2(1)]{ggs}, extending~\cite{gao}, passes Property D from \(a,b\) to \(ab\). Induction gives four terms repeated \(n-1\) times. They are distinct since otherwise \(n\) identical terms sum to zero.
\end{proof}

For $n\ge3$ the converse fails. Repeat $0,e_1,2e_1,e_2$ each $n-1$
times. Then $0+2e_1+(n-2)e_1=0$ uses $n$ terms.
The corollary supplies the Property D hypothesis for
$C_m\oplus C_{mn}$ ($m\ge2,n\ge1$) in~\cite[Theorem~3.1(2)]{schmid},
and for $s(C_2\oplus C_{2m}\oplus C_{2mn})=4m+4mn-1$
($m,n\ge2$) in~\cite[Theorem~3.2]{girardschmid}.
\section{Reduction to six-point blocks}\label{sec:red}

At \(6h\) terms we prove Theorem~\ref{thm:boundary}. At \(6h+1\) we still need the length \(p-1=2h\) in Theorem~\ref{thm:coverage}. The same partition argument begins both proofs.

\begin{lemma}\label{lem:red-rows}
Let \(T\) have \(6h\) terms, height at most \(h\), and masses \(a,b\le3h\) on two parallel rows with \(a+b\ge5h\). Then \(T\) covers every even length in \([2h,4h]\). If \(a+b<6h\), it covers the intervening odd lengths too.
\end{lemma}
\begin{proof}
Each mass is at least \(2h\). Deal each row cyclically into \(h\) pairs or triples of distinct entries. There are \(r=6h-a-b\le h\) pairs in total. Match the classes across rows so no pairs meet, then add an outlier to each group of five. The resulting blocks have types \((3,3)\) and \((3,2,1)\), up to interchanging rows.

For two choices in a block there are at least three ordinates admitting at least three abscissas each. In type \((3,3)\) normalize the rows to \(0,1\) and use ordinates \(0,1,2\). In type \((3,2,1)\) place the triple at zero, the pair at one, and the outlier at \(u\ne0,1\). Use \(0,1,u\). The fibre sizes follow from~\eqref{eq:red-cd} and complementation within a triple. Complementation in the block gives the same property for four choices.

For an odd length take three terms in one block of type \((3,2,1)\). The patterns
\((2,1,0)\), \((1,2,0)\), \((2,0,1)\), \((1,1,1)\) give ordinates \(1,2,u,u+1\), at least three distinct, each with at least three abscissas. In all other blocks take two or four. These fibre bounds survive the return to common coordinates. Apply~\eqref{eq:red-cd} first to the ordinates and then to the chosen fibres, using \(1+2h=p\) both times.
\end{proof}

\begin{proposition}\label{prop:red-concentrated}
Let \(S\) have \(N\in\{6h,6h+1\}\) terms, height at most \(h\) and at least \(3h\) terms outside every line. Suppose a line has mass at least \(3h\) or two parallel lines have joint mass at least \(5h\). At \(N=6h\), \(S\) covers every even length in \([2h,4h]\) and all lengths there unless two parallel lines cover it. At \(N=6h+1\), it covers \(2h\).
\end{proposition}
\begin{proof}
First suppose a line has mass at least \(3h\). Retain \(3h\) terms on it and \(3h\) outside. Put the line at ordinate zero. If there are \(h\) disjoint outside pairs of unequal ordinates, retain just these pairs and the line, \(5h\) terms in all. To take \(2h+d\) terms, \(0\le d\le h\), take one or both from each of \(d\) pairs and zero or one from every other pair. Each pair offers three ordinates, \(\{u,v,u+v\}\) or \(\{0,u,v\}\), since \(u,v\) are distinct and nonzero. By~\eqref{eq:red-cd} we can prescribe the ordinate with \(j\in[d,d+h]\) choices. The remaining \(2h+d-j\in[h,2h]\) terms on the line prescribe the abscissa. Padding extends \([2h,3h]\) to \([2h,4h]\).

Otherwise some outside ordinate has mass \(>2h\). Indeed, if the largest mass were at most \(2h\), we could retain \(2h\) terms with ordinate multiplicities at most \(h\) and deal into pairs. Now apply Lemma~\ref{lem:red-rows}. If every line has mass below \(3h\) but two parallel lines have joint mass at least \(5h\), retain their union and enough outliers to reach \(6h\), and apply the same lemma.
\end{proof}

It remains to consider
\begin{equation}\label{eq:red-strict}
 |S\cap L|<3h,\qquad |S\cap(L\cup L')|<5h
 \quad(L,L'\text{ distinct and parallel}).
\end{equation}
Call six distinct points \emph{admissible} if no two parallel lines cover them.
\begin{lemma}\label{lem:red-partition}
Under \eqref{eq:red-strict}, any $6h$ terms of $S$ partition into $h$ admissible sextets.
\end{lemma}
\begin{proof}
We use Edmonds' matroid partition theorem. Here a label is a point of the plane. Declare a set \(I\) of labels independent if
\begin{equation}\label{eq:red-independent}
 |I|\le6,\qquad |I\cap L|\le4,\qquad |I\cap(L\cup L')|\le5.
\end{equation}
To check augmentation, note that sets of size at most three
allow every addition. At size four only a collinear set forbids
additions, precisely on its line. An independent five-set has at
most one two-row cover. Covers in different directions intersect
in at most four points. Different covers in the same direction
intersect in at most one line, whereas the five-set is not collinear.
A four-point line also supplies
such a cover with the fifth point. Hence the forbidden additions
to a five-set are exactly its cover, if present. A larger independent
set cannot lie entirely in either forbidden locus, proving augmentation.
The bases of size six are precisely the admissible sets.

Make occurrence copies parallel (independence forbids repeated labels)
and let $E$ be the chosen $6h$ occurrences. For $F\subseteq E$, take a maximal independent label
set $I$ of size $r=r(F)$. The preceding description gives all rank
bounds. If $r\le3$, the support equals $I$, so $|F|\le hr$.
At rank four, either the support equals $I$ or lies on one line,
giving $|F|\le4h$ or $|F|<3h$. At rank five, it either equals
$I$ or lies in its two-row cover, giving $|F|\le5h$.
At rank six, $|F|\le|E|=6h$. Thus $|F|\le h r(F)$ always.
Now~\cite[Theorem~1]{edmonds} gives $h$
independent sets. Their sizes must all be six.
\end{proof}

At \(N=6h\), take three terms in \(t=1\) or \(2\) designated blocks and two or four in every other block. The lengths
\begin{equation}\label{eq:lengths}
             2h+t+2j,\qquad 0\le j\le h-t,
\end{equation}
give exactly \([p,2p-3]\). Taking one triple gives the odd lengths and taking two gives the even lengths. The choice of the blocks matters. From now through Appendix~\ref{sec:endpoint} we work with \(p\ge11\) in the block arguments. Appendix~\ref{sec:small} treats the smaller primes.
\section{A coefficient for prescribed sums}\label{sec:algebra}

A single coefficient can certify that every target occurs. Put $K=\overline{\mathbb F}_p$,
$h=(p-1)/2$, and $S_d=K[X,Y]_d$. Products of spaces mean spans of
ordinary polynomial products. Use the group algebra
\[
 R=K[\mathbb F_p^2]=K[X,Y]/(X^p,Y^p),\qquad
 g(a,b)=(1+X)^a(1+Y)^b.
\]
Here $X=g(1,0)-1$, $Y=g(0,1)-1$, and $g(z)g(w)=g(z+w)$.
The geometric-series identity gives
\begin{equation}\label{eq:top-group-element}
 X^{p-1}Y^{p-1}=\sum_{(a,b)\in\mathbb F_p^2}g(a,b),
 \qquad \sum_{a=0}^{p-1}(1+X)^a=X^{p-1}.
\end{equation}
Thus every nonzero element of the one-dimensional top degree has full
group support.

For a block $B$ we form linear combinations
$\sum_{z\in\Sigma_k(B)}c_zg(z)$. Multiplying over disjoint blocks adds the prescribed selection counts. With $h$ blocks and top degree
$2p-2=4h$, we seek a leading term of degree four from each block.
Let $L_k(B)\subseteq S_4$ consist of the degree-four parts of these combinations with all lower terms zero.
Write $\rho_d(A)$ for the evaluation rank of polynomials of total
degree at most $d$ on a finite set $A$.

\begin{lemma}[Quartic symbols]\label{lem:moment-rank}
For $A=\Sigma_k(B)$, the elements of $L_k(B)$ are exactly
\begin{equation}\label{eq:quartic-symbol}
 F=\frac1{24}\sum_{(a,b)\in A}c_{a,b}(aX+bY)^4,
 \qquad \sum_{z\in A}c_z f(z)=0\quad(f\in K[x,y]_{\le3}).
\end{equation}
Their dimension is $\rho_4(A)-\rho_3(A)$.
\end{lemma}
\begin{proof}
For $i+j<p$, the coefficient $\binom ai\binom bj$ of $X^iY^j$
in $g(a,b)$ has leading term $a^ib^j/(i!j!)$.
The invertible triangular change from these polynomials to monomials
identifies cancellation below degree four with the stated moment
conditions, and gives $F$. If $E_d$ is the evaluation space through
degree $d$, the symbol map has domain $E_3^\perp$ and kernel
$E_4^\perp$, proving the dimension formula.
\end{proof}
Linear changes of point coordinates make the corresponding substitutions
in the symbols.

Translation multiplies a combination by \(g(u)\) with constant term one. Negation preserves its leading quartic. Complementing within \(B\) therefore gives
\begin{equation}\label{lem:choice-flexibility}
              L_{|B|-k}(B)=L_k(B).
\end{equation}
For six distinct points put \(L(B)=L_2(B)=L_4(B)\). Call a quartic space \emph{large} if it has dimension at least three. Call an admissible sextet \emph{good} if \(L(B)\) is large and \emph{deficient} otherwise.

For example, a translated grid \(z+\{0,1,2\}^2\) in \(\Sigma_2(B)\) supplies \(g(z)X^2Y^2\) by second differences in both coordinates, so \(X^2Y^2\in L(B)\).

\begin{lemma}[Top coefficient]\label{lem:top-coefficient}
For disjoint blocks $B_1,\ldots,B_h$ and $V_i\subseteq L_{k_i}(B_i)$,
if $\prod_iV_i$ contains $F$ with $[X^{p-1}Y^{p-1}]F\ne0$, then
$\Sigma_{\sum_i k_i}(B_1\cdots B_h)=\mathbb F_p^2$.
It suffices that $F$ have a linear factor of multiplicity exactly $p-1$.
\end{lemma}
\begin{proof}
Lift each product of symbols to a product of choice combinations and
extend linearly. The result is supported on the required sums.
Its lowest possible degree is $4h=2p-2$, and all higher degrees vanish
in $R$. Only the stated monomial survives, so
\eqref{eq:top-group-element} proves coverage.
Frobenius shows that invertible linear substitutions preserve
$(X^p,Y^p)$ and hence top-degree nonvanishing. In coordinates $U,V$,
a form $U^{p-1}G$ with $U\nmid G$ and $\deg G=p-1$ has nonzero
$U^{p-1}V^{p-1}$ coefficient.
\end{proof}

An order at a linear factor means its multiplicity. A direction vector
$(a,b)$ specifies the factor $aX+bY$, which vanishes at the projective point $[-b:a]$.

\begin{lemma}[Orders and dimensions]\label{lem:product-dimension}
At a fixed projective point a $d$-dimensional form space has exactly
$d$ attainable vanishing orders. For nonzero homogeneous spaces,
$\dim(UV)\ge\dim U+\dim V-1$, without a characteristic restriction.
\end{lemma}
\begin{proof}
Eliminating lowest coefficients gives a basis with distinct orders, precisely the attainable orders. If \(U,V\) have order sets \(A,B\), products attain \(A+B\). Forms of distinct orders are independent, and \(|A+B|\ge |A|+|B|-1\) for finite sets of integers.

\end{proof}

\begin{lemma}[Generic orders]\label{lem:generic-orders}
If $V\subseteq S_d$ has dimension $r$ and $d<p$, then outside
finitely many projective points it attains orders $0,\ldots,r-1$.
More generally, the conclusion holds after dividing out a common factor $D$
when $d-\deg D<p$, at points outside its zeros.
\end{lemma}
\begin{proof}
Dehomogenize and take a basis $f_j$ of distinct degrees
$e_1<\cdots<e_r\le d$. Its ordinary Wronskian has leading coefficient
$(\prod_j\operatorname{lc}(f_j))\prod_{i<j}(e_j-e_i)$
by the falling-factorial Vandermonde determinant.
It is nonzero since $d<p$. Outside its roots the derivative map
through order $r-1$ is onto. Prescribing the first nonzero derivative
gives each required order, since those factorials are invertible.
The infinite field $K$ permits one point for finitely many spaces.
Apply this to $D^{-1}V$. Multiplication by $D$ preserves orders away
from its zeros.
\end{proof}

\begin{lemma}[Good blocks]\label{lem:all-good}
The product of $h$ quartic spaces of dimension at least three survives
in the top degree.
\end{lemma}
\begin{proof}
Since $4<p$, choose a common generic point and order two in every
factor. Their product has order $2h=p-1$, so
Lemma~\ref{lem:top-coefficient} applies.
\end{proof}
\section{Quartics from six points}\label{sec:class}
For \(p\ge11\) and an admissible sextet \(B\), put \(D(B)=\Sigma_2(B)\). By Lemma~\ref{lem:moment-rank}, \(B\) is good if quartics add at least three dimensions to the cubic evaluations on \(D(B)\). A \emph{pencil} is a two-dimensional space of forms.

\begin{proposition}\label{prop:class-deficient}
Every admissible sextet with at least thirteen pair sums is good. Up to affine change of coordinates, the deficient sextets fall into the five classes below. A \emph{prism} consists of three pairs $t_i,t_i+v$ on distinct lines parallel to $v$. An \emph{arc} has no collinear triple. Put~\mbox{$J=\{(0,0),(1,0),(2,0),(0,1),(1,1)\}$}. In type $R$, $U$ is the triple direction and $U,V$ are independent.
\begingroup\small\setlength{\arraycolsep}{4pt}
\begin{equation}\label{eq:class-exceptional}
\begin{array}{@{}clcccl@{}}
\text{type}&\text{geometry}&|D(B)|&\text{collinear triples}&\dim L(B)&L(B)\\ \hline
A&\text{prism}&12&0&2&\text{coprime quartic pencil}\\
R&\text{prism}&12&1&2&U^2\langle U^2,V^2\rangle\\
C&J\cup\{(0,2)\}&12&3&2&XY(X-Y)K[X,Y]_1\\
D&J\cup\{(1,2)\}&12&2&2&XY^2K[X,Y]_1\\
E&J\cup\{(1,-1)\}&11&2&1&\langle X^2Y^2\rangle
\end{array}
\end{equation}\endgroup
We call $C,D,E$ \emph{exceptional}. Each supplies order two at every triple direction, and a quartic split on those directions with multiplicities at most two.
\end{proposition}
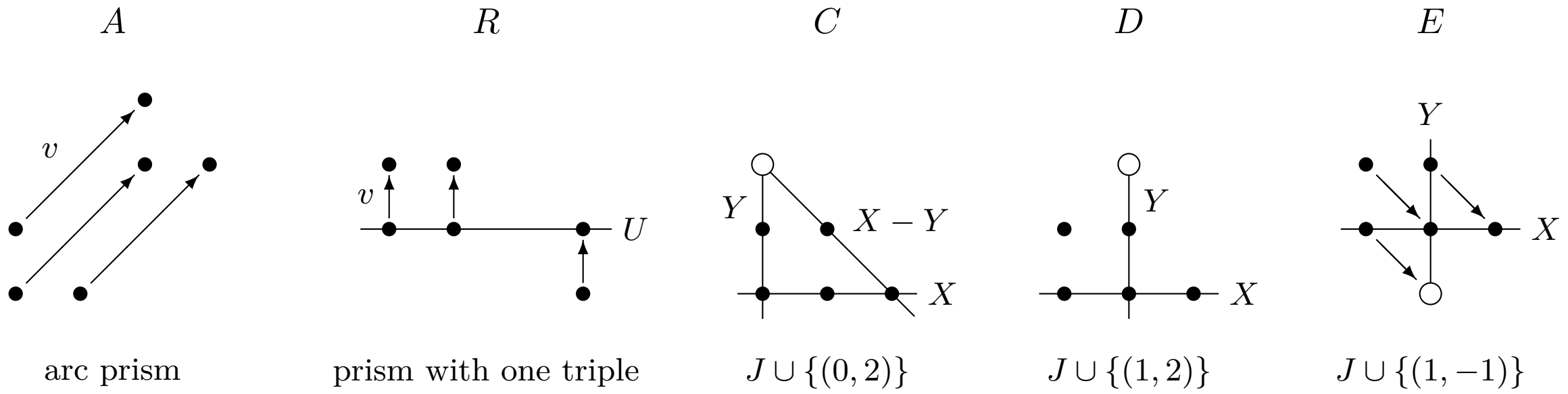
\begin{figure}[H]
\centering
\begingroup
\setlength{\unitlength}{1pt}
\begin{picture}(448,112)
  \thinlines
  % Lattice step: 18pt.  Solid dots: labels.  Open circle: the sixth point of C, D, E.
  % Arrows: the three pairs t_i -> t_i+v of a prism.  Thin lines: collinear triples.
  %
  % ---- Type A: the arc prism {(0,0),(1,0),(0,1)}+{(0,0),(2,2)} ----
  \put(17,31){\vector(1,1){30}}
  \put(35,31){\vector(1,1){30}}
  \put(17,49){\vector(1,1){30}}
  \put(14,28){\circle*{3.6}}
  \put(32,28){\circle*{3.6}}
  \put(14,46){\circle*{3.6}}
  \put(50,64){\circle*{3.6}}
  \put(68,64){\circle*{3.6}}
  \put(50,82){\circle*{3.6}}
  \put(26,66){\makebox(0,0)[br]{\small $v$}}
  \put(41,104){\makebox(0,0){$A$}}
  \put(41,6){\makebox(0,0){\small arc prism}}
  % ---- Type R: {(0,0),(1,0),(3,0),(0,1),(1,1),(3,-1)} ----
  \put(110,46){\line(1,0){70}}
  \put(183,46){\makebox(0,0)[l]{\small $U$}}
  \put(118,49){\vector(0,1){12}}
  \put(136,49){\vector(0,1){12}}
  \put(172,31){\vector(0,1){12}}
  \put(118,46){\circle*{3.6}}
  \put(136,46){\circle*{3.6}}
  \put(172,46){\circle*{3.6}}
  \put(118,64){\circle*{3.6}}
  \put(136,64){\circle*{3.6}}
  \put(172,28){\circle*{3.6}}
  \put(114,55){\makebox(0,0)[r]{\small $v$}}
  \put(145,104){\makebox(0,0){$R$}}
  \put(145,6){\makebox(0,0){\small prism with one triple}}
  % ---- Type C: J and (0,2) ----
  \put(215,28){\line(1,0){50}}
  \put(268,28){\makebox(0,0)[l]{\small $X$}}
  \put(222,21){\line(0,1){40}}
  \put(218,52){\makebox(0,0)[r]{\small $Y$}}
  \put(224.2,61.8){\line(1,-1){40}}
  \put(247,48){\makebox(0,0)[l]{\small $X-Y$}}
  \put(222,28){\circle*{3.6}}
  \put(240,28){\circle*{3.6}}
  \put(258,28){\circle*{3.6}}
  \put(222,46){\circle*{3.6}}
  \put(240,46){\circle*{3.6}}
  \put(222,64){\circle{6}}
  \put(240,104){\makebox(0,0){$C$}}
  \put(240,6){\makebox(0,0){\small $J\cup\{(0,2)\}$}}
  % ---- Type D: J and (1,2) ----
  \put(299,28){\line(1,0){50}}
  \put(352,28){\makebox(0,0)[l]{\small $X$}}
  \put(324,21){\line(0,1){40}}
  \put(328,54){\makebox(0,0)[l]{\small $Y$}}
  \put(306,28){\circle*{3.6}}
  \put(324,28){\circle*{3.6}}
  \put(342,28){\circle*{3.6}}
  \put(306,46){\circle*{3.6}}
  \put(324,46){\circle*{3.6}}
  \put(324,64){\circle{6}}
  \put(324,104){\makebox(0,0){$D$}}
  \put(324,6){\makebox(0,0){\small $J\cup\{(1,2)\}$}}
  % ---- Type E: J and (1,-1); also a prism, with v=(1,-1) ----
  \put(383,46){\line(1,0){50}}
  \put(436,46){\makebox(0,0)[l]{\small $X$}}
  \put(408,31){\line(0,1){40}}
  \put(408,75){\makebox(0,0)[b]{\small $Y$}}
  \put(393,61){\vector(1,-1){12}}
  \put(411,61){\vector(1,-1){12}}
  \put(393,43){\vector(1,-1){11}}
  \put(390,46){\circle*{3.6}}
  \put(408,46){\circle*{3.6}}
  \put(426,46){\circle*{3.6}}
  \put(390,64){\circle*{3.6}}
  \put(408,64){\circle*{3.6}}
  \put(408,28){\circle{6}}
  \put(408,104){\makebox(0,0){$E$}}
  \put(408,6){\makebox(0,0){\small $J\cup\{(1,-1)\}$}}
\end{picture}
\endgroup
\caption{The five deficient types. Arrows pair \(t_i\) with \(t_i+v\) in each prism (\(A,R,E\)). Lines without arrows mark collinear triples and their direction factors. In \(C,D,E\) the five solid dots form \(J\) and the open circle is the sixth point.}
\label{fig:exceptional-sextets}
\end{figure}
We can assign triples to just one or two blocks. The classification tells us how to use the remaining pair spaces. For types \(A,R\) in Figure~\ref{fig:exceptional-sextets}, triples give a fourth dimension. With an exceptional block we arrange to pair the large factors.

\begin{lemma}\label{lem:class-six}
If $\rho_2(B)=6$, then $\rho_3(D(B))=10$.
\end{lemma}
\begin{proof}
Assume \(B\) has \emph{quadratic rank six}, that is, \(\rho_2(B)=6\). We show that a cubic vanishing on the pair sums also vanishes at each \(2b_i\), then use second moments to eliminate its cubic part.
Write \(b_i=(x_i,y_i)\). Let \(W\subset K^6\) be the three-dimensional space of affine evaluations on \(B\) and put \(V=W^\perp\). The second-moment map \(u\mapsto\sum_i u_i(x_i^2,x_i y_i,y_i^2)\) from \(V\) to \(K^3\) is an isomorphism, since its kernel annihilates all quadratic evaluations.

Let a cubic $g$ vanish on $D(B)$. The matrix $(g(b_i+b_j))$ is diagonal, say $T$. Each term of $g(s+t)$ is affine in at least one variable, so $u^{\mathsf T}Tv=0$ for $u,v\in V$.
If $T$ has nonempty proper support $I$ of size $s$, the projection of $V$ to $K^I$ is totally isotropic for a nondegenerate diagonal form, hence has dimension at most $\lfloor s/2\rfloor$. Its kernel has dimension $6-s-\rank(W|_{I^c})$, giving projection dimension
\[
 s-3+\rank(W|_{I^c})\ge1,2,2,3,3\qquad(s=1,\ldots,5).
\]
Here four collinear labels are impossible, since their quadratic rows would have rank at most three and the six rows rank at most five.

Each bound exceeds \(\lfloor s/2\rfloor\). Full support gives $TV\subseteq V^\perp=W$, hence $TV=W$ by dimensions and $T^{-1}W=V$. Thus $\sum_iT_{ii}^{-1}a(b_i)b(b_i)=0$ for all affine $a,b$. Their products span the quadratics, contradicting rank six. Consequently $T=0$.

Pair this zero matrix with $u\in V$ and a zero-mass vector $v$. Only the cubic part of bidegree $(2,1)$ survives. If
$g_3=\alpha x^3+\beta x^2y+\gamma xy^2+\delta y^3$, its matrix between second and first moments is
\[
 \begin{pmatrix}3\alpha&\beta\\2\beta&2\gamma\\\gamma&3\delta\end{pmatrix}.
\]
First moments on zero-mass vectors are surjective because $B$ affinely spans the plane. The second-moment isomorphism therefore forces this matrix to vanish, so $g_3=0$. The remaining quadratic vanishes on $b_1+B$ and is zero by quadratic rank six.
\end{proof}

Row interpolation gives
\begin{equation}\label{eq:class-row}
 \rho_d\ge\sum_{i=1}^{\min(r,d+1)}\min(n_i,d+2-i)
\end{equation}
for parallel rows of sizes $n_i$ in any order, by multiplying univariate polynomials by the preceding row equations.

\begin{lemma}\label{lem:class-many}
Suppose every line contains at most five points of $D=\Sigma_2(B)$. Then $\rho_4-\rho_3\ge3$ if $|D|\ge14$, or if $|D|\ge13$ and a nonzero cubic vanishes on $D$.
\end{lemma}
\begin{proof}
Every conic contains at most ten sums. Reducible conics follow from the line bound. For an irreducible conic, join labels whose sum lies on it. Two vertices have at most two common neighbors. Indeed, two translates differ by a nonzero affine polynomial since invariance would make the quadratic univariate. If there are at least eleven edges, counting pairs of neighbors gives
$30\ge\sum_i\binom{d_i}{2}\ge30$, degrees $4,4,4,4,3,3$, and two common neighbors per pair. The adjacency matrix satisfies $M^2=2\mathbf J+\operatorname{diag}(d_i-2)$. Commuting with $M$ gives $(2-M_{ij})(d_i-d_j)=0$, a contradiction.

If a cubic $C$ vanishes, every vanishing quartic is its multiple. Otherwise B\'ezout, after removing a common factor of degree $0,1,2$, allows at most $12,5+6,10+2$ common points. Thus $\rho_4=12,\rho_3\le9$.

Suppose now that \(\rho_3=10\) and \(|D|\ge14\). We show that a quartic rank defect forces three quartics to share a conic or a cubic. In either case all the points would lie on a cubic.

First, if \(|D|\ge\rho_{j-1}+2\) and no \(j+2\) points are collinear, then \(\rho_j\ge\rho_{j-1}+2\). Extend a basis of degree-\((j-1)\) evaluation rows by two more points. On these \(\rho_{j-1}+2\) points a nonzero degree-\(j\) relation \(\lambda\) would put \(\lambda,x\lambda,y\lambda\) in the two-dimensional relation space at degree \(j-1\). Their dependence confines the support of \(\lambda\) to a line. At most \(j+1\) points lie there, contradicting univariate interpolation. Thus \(\rho_4\ge12\).

If \(\rho_4=12\), extend ten independent cubic rows to a basis of twelve quartic rows and add two more points. These fourteen points have ranks \(10,12,14\) in degrees three to five, by the same bound at \(j=5\). After homogenization the three independent vanishing quartics \(F,G,H\) have nine coordinate multiples in a space of dimension \(21-14=7\). We use the resulting two linear relations to extract a common factor of degree two or three. The two coefficient rows remain independent over the fraction field. Each is primitive, since a common linear factor would give a constant relation among \(F,G,H\), so any proportionality factor would be constant.

Divide their cross product by its entry gcd to obtain a primitive row \(\mathbf c\) of degree at most two. Then \((F,G,H)=q\mathbf c\), with \(q\) polynomial since its denominator divides every entry. Independence excludes degree four for \(q\), leaving two or three. For a cubic the three independent residual linear forms have no common projective zero. For a conic at least four points lie outside it. Three independent residual quadratics vanish there, so these points are collinear. Indeed, any four points not all on a line impose four independent quadratic conditions. Thus either \(q\), or \(q\) times a line equation, contradicts cubic rank ten.
\end{proof}

\begin{proof}[Proof of Proposition~\ref{prop:class-deficient}, up to the spaces computed in Lemma~\ref{lem:class-prism}]
Goodness follows from \(\rho_4\ge13\), or from \(\rho_4\ge12\) and a vanishing cubic, since \(\rho_3\le10\).

\emph{Arc sextets.} Fix a linear functional and an ordinate of the sumset. Each fibre on \(B\) has size at most two. Distinct fibres of sizes \(s,t\) with levels adding to that ordinate give at most \(st\le s+t\) sums, with equality only if \(s=t=2\). A fibre paired with itself gives fewer sums than labels. Six sums would therefore require a partition of six labels into groups of four. Thus each line contains at most five sums, and Lemma~\ref{lem:class-many} applies as soon as there are fourteen sums.

A pair-sum collision is a parallelogram. A four-set has at most one collision, since two pairings force $2(x-y)=0$ for distinct labels. Two collision four-sets cannot share three labels, since distinct completions $a+b-c,a+c-b$ are collinear with $a$. Their complementary pairs in $B$ are therefore disjoint. Two collisions partition $B$ into three pairs, related by equal sums or equal oriented differences. Two relations of the same kind force the third. Equal differences give a prism. Equal sums give $B=\{\pm a,\pm b,\pm c\}$ with thirteen sums. In the mixed case a third collision would have to complement the third pair. By transitivity it would impose both types on one four-set. This is impossible by the preceding four-set observation. Thus the mixed case has exactly two collisions and thirteen sums.

In the symmetric case \(D(B)\) consists of zero and the opposite pairs represented by \(a\pm b,a\pm c,b\pm c\). Their six directions are distinct, since a coincidence would give three collinear labels (for instance \(a+b\) and \(a+c\) are differences from \(-a\)). By Lemma~\ref{lem:class-many} we may assume \(\rho_3=10\). Evaluations split by parity. The odd part has rank six in both degrees three and four. Homogeneous quartics have rank five on the six representatives. If adjoining $x^2,xy,y^2$ adds no rank, quartics $F,G,H$ representing them satisfy $yF=xG,yG=xH$ since the differences are quintics vanishing in six directions. Hence $(F,G,H)=(x^2,xy,y^2)Q$, forcing $Q=1$ at twelve sums, contrary to the conic bound. The even part, including the constant, has rank seven, so $\rho_4=13$.

In the mixed case five sums interpolate independently. We seek eight independent restrictions of quartics vanishing on those five. Center the common pair to obtain $\{\pm a,\pm b,c\pm b\}$, with equal sums on the first two pairs and equal differences on the last two. Since dependent $b,c$ would give four collinear labels, normalize $c=(1,0),b=(0,1),a=(s,t)$. Then $s\ne0,\pm1$, $t\ne\pm1$. After translation by $-c$, five sums are $E_0=\{0,(\pm1,0),(0,\pm2)\}$. The other eight satisfy $Z=2x+1=2sr+w$, $y=tr+z$, with independent signs $r,w,z$. They are distinct because $|D|=13$, and $xy\ne0$ by the exclusions on $s,t$. For $t=0$, row sizes $(4,4,3,1,1)$ suffice.

Otherwise divide by $xy$ the evaluations of the quartics $xyP_2$ ($\deg P_2\le2$), $x(x^2-1),x^2(x^2-1)$ vanishing on $E_0$. A sign character is a product of sign variables. Parity refers to simultaneous reversal $(r,w,z)\mapsto(-r,-w,-z)$. Quadratics in $Z,y$ span every even function on the sign cube, since they give the four characters $1,rw,rz,wz$ by
\[
 Z^2=4s^2+1+4srw,\qquad y^2=t^2+1+2trz,\qquad
 Zy=2st+trw+2srz+wz.
\]
They also supply $Z,y$. Subtracting the even parts of the other two functions leaves $(Z^2-3)/(4y),(-3Z^2+3)/(8y)$, hence $1/y,rw/y$. Since $1/y=(tr-z)/(t^2-1)$, the functions $y,1/y$ recover $r,z$. Then $Z$ gives $w$, and $rw/y$ gives $rwz$. Thus all eight evaluations are independent. The five points of $E_0$ interpolate independently by $1,x,y,x^2,y^2$, so $\rho_4=13$.

\emph{Four collinear labels.} First take the sums involving a label on that line. Their three rows have sizes at least $(5,4,4)$. On this set, \eqref{eq:class-row} gives $\rho_4\ge12$, while the product of the row equations gives $\rho_3\le9$. If the remaining pair sum lies on an existing row, these bounds suffice. On a new row it is separated by that product, raising the fourth rank by one and the third by at most one.

\emph{A triple, a pair and a singleton.} Assume no four collinear. Two triple rows are inadmissible. For profile $(3,2,1)$, use rows $A,C,\{d\}$ at ordinates $0,1,t$, $t\ne0,1$, and put $s=|A+C|\ge4$. Unless $t=2,-1$, sum-row sizes $(s,3,3,2,1)$ give $\rho_4\ge13$. At $t=2$ they are $(s,3,q,2)$, where $q=|(A+d)\cup\{\sigma(C)\}|\in\{3,4\}$. Only $s=4,q=3$ survives, since otherwise orders $(5,3,3,2)$ or $(4,4,3,2)$ suffice.

At $t=-1$ they are $(s,u,3,1)$, with $u=|(\sigma(A)-A)\cup(C+d)|$. If $u=3$, write $C+d=\{a_1+a_3,a_2+a_3\}$. Then $(a_3-d,1)$ pairs the six labels into a prism. If $u\ge4$ and $\max(s,u)\ge5$, order $(5,4,3,1)$ suffices. Thus only $s=u=4$ remains.

The equality $s=4$ means two translates of $A$ overlap in two points. Their two same-step edges on three points form a path, forcing a progression. Normalize $A=\{0,1,2\},C=\{0,1\}$. The remaining parameters are $(t,d)=(2,-1),(2,0),(2,1),(-1,0),(-1,3)$, giving $C,D$ under $(x,y)\mapsto(2-x-y,y)$, $(x,y)\mapsto(y+1-x,x)$ and their compositions.

\emph{A triple and three singleton rows.} Suppose every triple direction has profile $(3,1,1,1)$. Each sum-line in such a direction gets at most three sums from the triple and one from the other labels. In other directions the fibre sizes are at most two, so the arc count again gives at most five sums per line. Lemma~\ref{lem:class-many} handles fourteen or more sums. Write the triple on $y=0$ with abscissas $A$, and the other labels as $b_i$ at distinct nonzero ordinates $y_i$. Four triple rows already give twelve sums. The three other sums $b_j+b_k$ have distinct ordinates. At most one is zero and at most one equals $y_i$ for the remaining index, since two such equalities force a zero ordinate. Thus there are at least thirteen sums.

At thirteen sums one singleton remains and two sums collide, one on the row of ordinate zero. Cubics $P_3(y),Q_3(y)$ independently prescribe constants and linear coefficients on the four rows. Modulo $P_3+xQ_3$, the residual quadratic coefficients of $x^2,x^2y,x^2y^2,x^3,x^3y$ are $1,y,y^2,S,yS$, where $S$ sums each row's abscissas. If \(S,yS\) both have degree at most two on the four ordinates, \(S\) is affine. Otherwise the five functions span four dimensions.

Affineness makes the centroids $2m,m+b_i$ collinear, with $m=(\sigma(A)/3,0)$. The two opposite-ordinate labels then sum to $2m$. Their zero-row collision gives $2m\in\sigma(A)-A$, so $m\in A$. Translating the collinear centroids by $-m$ gives four collinear labels $m,b_1,b_2,b_3$, excluded here. The twelve points therefore have quartic rank twelve. The product of their row equations separates the singleton. This leaves only prisms and $C,D$.
\end{proof}

\begin{lemma}\label{lem:class-prism}
Admissible prisms have quadratic rank six. Apart from type $E$, they are $A$ or $R$, with twelve sums and the spaces above. Their reduced pencil ratios have degrees four and two, respectively.
\end{lemma}
\begin{proof}
Write $B=\{0,a,b\}+\{0,c\}$, $c=ua+vb$, and $(t_1,t_2,t_3)=(0,a,b)$. Use coordinates in the basis $a,b$ for points and the corresponding linear forms $X,Y$ for symbols. The base is a triangle by admissibility. A vanishing quadratic has translation difference zero on the triangle, hence identically zero. It depends only on projection modulo $Kc$ and has three roots, so vanishes. For an arc prism the nine cross-column sums $t_j+t_k+\varepsilon c$ ($j<k$, $\varepsilon=0,1,2$) form three rows. A coincidence with $2t_i+c$ forces $2t_i=t_j+t_k+rc$, $r=0,\pm1$, a collinear triple. Thus there are twelve sums and
\begin{equation}\label{eq:class-nonzero}
 uv(u^2-1)(v^2-1)(u+v)((u+v)^2-1)\ne0.
\end{equation}
Put $A_0=u(u^2-1),B_0=v(v^2-1)$. In descending monomial order its quartic generators are
\begin{equation}\label{eq:class-prism-forms}
\begin{aligned}
\Phi&=(uA_0,4vA_0,6uv(uv+1),4uB_0,vB_0),\\
\Psi&=(A_0,-2A_0,-3uv(u+v),-2B_0,B_0).
\end{aligned}
\end{equation}
Both symbols belong to the pair space of every admissible prism, including those with a collinear triple. To see this, translate the sums by $-c$. They contain the quadratic interpolation grid $E_1=\{0,(2,0),(0,2),(1,0),(0,1),(1,1)\}$ and $m\pm c$, $m=(1,0),(0,1),(1,1)$. Subtract the quadratic interpolant on $E_1$ and, in the indicated order of $m$, form half-differences $O_m$ and half-sums $T_m$ of the residual at $m\pm c$. With $z=(v,u,-u-v)$, the functionals $z\cdot O+\sum T_m$ and $\sum O_m+z\cdot T$ annihilate cubics and have symbols $-\Phi/24,\Psi/12$. The program \texttt{prior/opening/boundaries/check.py} checks these identities on falling factorials and computes the B\'ezout determinant. For an arc prism, writing \(f(s)=\Phi(s,1)\) and \(g(s)=\Psi(s,1)\), we obtain
\[
\begin{aligned}
 &\det\left([s^it^j]\frac{f(s)g(t)-f(t)g(s)}{s-t}\right)_{i,j=0}^3\\
 &\qquad=729u^4v^4(u^2-1)^2(v^2-1)^2(u+v)^4((u+v)^2-1)^2\ne0.
\end{aligned}
\]
By~\eqref{eq:class-nonzero} the forms are thus coprime and independent. They span by Lemma~\ref{lem:class-six}.

A prism triple normalizes to $\{(0,0),(1,0),(z,0),(0,1),(1,1),(z,-1)\}$, $z\ne0,1$, since its partners must split between the two sides. A second triple requires $(z+j)/2\in\{0,1,z\}$, $j=0,1$, hence $z=2,-1$. These are $E$, via $(x,y)\mapsto(x+y,1-x)$ and reflection $x\mapsto1-x$. Otherwise the sum-row sizes are $(3,3,5,1)$.

Replacing $y$ by $1-y$ gives the prism with $a=(z,1)$, $b=(1,0)$ and $c=(0,1)=a-zb$. Thus $u=1,v=-z$, and $Y$ represents the horizontal triple direction. Then $\Phi+2\Psi=(v+2)v(v^2-1)Y^4$, and $\Psi$ modulo $Y^4$ is a nonzero multiple of $Y^2(X+(v-1)Y/3)^2$, proving $R$.

For \(C,D,E\), the horizontal triple and the three noncollinear points off its line give quadratic rank six. Thus \(\dim L(B)\le|D(B)|-10\). The leading quartics of the following elements of \(R\) attain this bound.
\[
\begin{array}{c|l}
 C&X^2Y(X-Y),\quad XY^2(X-Y)\\
 D&g(1,0)X^2Y^2,\quad g(1,0)XY^3\\
 E&g(1,-1)X^2Y^2 .
\end{array}
\]
Indeed, expanding \(X=g(1,0)-1\), \(Y=g(0,1)-1\) and \(X-Y=g(1,0)-g(0,1)\) gives only pair sums of the indicated sextet. For instance, the last support is \(\{1,2,3\}\times\{-1,0,1\}\). This proves~\eqref{eq:class-exceptional}. Triple directions follow from the coordinates.

\end{proof}
\section{Choosing three points}\label{sec:triples}

Taking three terms removes every dimension defect in Proposition~\ref{prop:class-deficient}. The reason is that complementary triples determine the same point on a quadratic cone.

\begin{lemma}\label{lem:triples}
For every admissible sextet \(B\), \(\dim L_3(B)\ge3\). For types \(A,R\) it is at least four.
\end{lemma}
\begin{proof}
If four labels lie at ordinate zero, the remaining ordinates \(a,b\) are nonzero and distinct. The triple sums at \(a,b\) each have at least five abscissas, since the four labels give at most one pair collision. Those at \(0,a+b\) each have at least four. For \(a+b\ne0\), row interpolation~\eqref{eq:class-row} gives \(\rho_4\ge5+4+3+2=14\) and \(\rho_3\le10\). For \(a+b=0\), it gives \(\rho_4\ge12\) and the three row equations give a vanishing cubic, so \(\rho_3\le9\).

Assume henceforth that no four labels are collinear. Put
\[
 T=\Sigma_3(B)-\tfrac12\sigma(B),\qquad
 Z=\{(x^2,xy,y^2):(x,y)\in T\}\subset\{(u,v,w):uw=v^2\}.
\]
Since \(T=-T\), even and odd evaluations split. The odd parts through degrees three and four agree. The even parts are pullbacks of affine and quadratic functions on \(Z\), respectively. Thus \(\dim L_3(B)=\rho_2(Z)-\rho_1(Z)\).
The ten unordered partitions into triples give the points of \(Z\), called nodes, with repetitions. Since \(\rho_1(Z)\le4\), seven independent quadratic conditions suffice. We first bound the number of nodes and their concentration on planes and lines.

\smallskip\noindent\emph{There are at least seven distinct nodes.}
When two partitions give the same node, orient their triples to have equal sums. They share one label, since two common labels would force the third. Cancellation gives a parallelogram. Conversely each parallelogram determines one collision, as using either unused label gives complementary partitions. Two distinct partitions cannot both give the origin, since complementing one would then give equal sums sharing two labels.

If \(\rho_2(B)=6\), three pairs cannot have equal sum. They would split \(B\) into three opposite pairs after translation, giving a relation among \(1,x^2,xy,y^2\). Four parallelograms would therefore leave at most eleven pair sums. By Lemma~\ref{lem:class-six} the pair space would have dimension at most one, forcing type \(E\). In \(E\) there are \(3,4,4,3\) distinct triple sums on the rows \(-1,0,1,2\), giving at least seven nodes.

Otherwise \(B\) lies on a conic over \(\Fp\). Subtracting the equation at opposite vertices in the two independent diagonal directions shows that every parallelogram center is a critical point. Two such points would make the quadratic part singular. Translating one to zero would then give an equation in one linear coordinate, covering \(B\) by two parallel lines. Thus all parallelograms have the same center. There are at most \(\binom32\) of them.

\smallskip\noindent\emph{Every plane misses at least two nodes.}
Suppose \(Q(z)+c\) vanishes on \(T\) except possibly on one sign orbit, where \(Q\) is a nonzero homogeneous quadratic. Call the partitions giving nonzero values exceptional and write \(\beta\) for the polar form. For labels \(a,b\) on the same side in every exceptional partition, compare the centered sums from \(a+i+j\) and \(b+i+j\) for each pair of the other four labels. Neither partition is exceptional, so \(\beta(a-b,i+j)\) is constant. The four labels span affinely, forcing \(a-b\) into the radical.

With no exception all differences work. With one, the within-side differences span by admissibility. With two, label the points so that \(b_1+b_2+b_3=b_1+b_4+b_5\) gives the two exceptions. Then \(b_2-b_3\) and \(b_4-b_5\) lie in the radical. They are independent since the segments share a midpoint and no four labels are collinear.

With at least three exceptional partitions, orient three triples to equal sums. They meet pairwise in one label. A label common to all three would require seven labels in total, so the three intersections are distinct. Write them as \(abd',adb',bda'\). Then \(a'-a=b'-b=d'-d=v\ne0\). The base \(a,b,d\) is a triangle by admissibility. The exceptional values are \(\pm v/2\). For each base difference \(w\), taking both points of one column and omitting another gives both \(w\pm v/2\). Neither is exceptional since \(w\ne0,\pm v\). Comparing them puts \(v\) in the radical. But \(3v/2\) occurs and is regular with the same \(Q\)-value as \(v/2\), a contradiction.

\smallskip\noindent\emph{At least four nodes lie off each generator.}
A generator is the image line of a direction under \((x,y)\mapsto(x^2,xy,y^2)\) over \(K\). A generator with no nonzero node already misses at least six nodes. Otherwise its direction is defined over \(\Fp\). Project along this direction. Partitions on the generator have equal projected side sums. Any two differ by a swap of labels with the same ordinate, after orienting the sides suitably.

If an ordinate occurs three times, put it at zero. Either the three zeros occur together, or two occur with an outside ordinate equal to half the total. At most one outside label can have that ordinate, since otherwise the third is zero. The alternatives exclude each other, giving at most three partitions. Otherwise fix one qualifying partition, if any. Two or fewer swaps give at most three partitions, leaving at least four nodes off the generator. Three swaps require three doubled classes split across the sides. In that case the three ordinates have at least two nonzero differences up to sign since \(p>3\). Double one class, omit another and take either label from the third. Each difference gives two centered sums distinct even up to sign. Thus in all cases at least four nodes lie off the generator.

\smallskip\noindent\emph{Interpolation.}
Suppose first that no three nodes are collinear. Choose a plane containing a maximum number \(r\) of nodes. If \(r\ge5\), any five in it impose independent quadratic conditions, since two lines can cover four and avoid the fifth. Two outside give two further conditions by multiplying the plane equation by affine forms. For \(r=4\), use four in the plane and three noncollinear nodes outside. For \(r=3\), any seven work. Two planes through disjoint triples separate the seventh.

A line through three nodes lies on the cone and is a generator. Indeed, its span is totally isotropic for the nondegenerate form \(uw-v^2\), hence has dimension one. Put this direction at \(y=0\). Its nodes give three conditions via \(1,x^2,x^4\). The even polynomials vanishing on \(y=0\) include \(y\) times every linear or homogeneous cubic form.

Choose one representative of each remaining sign orbit and divide by \(y\). Homogeneous cubics give rank \(\min(4,d)\) on \(d\) distinct directions. For \(d=3\), some direction occurs at least twice. A linear form nonzero there adds a dimension because the two scalings have distinct squares. For \(d=2\), each direction occurs at least twice, since a plane through the original generator and one more misses at least two nodes. Two linear forms separating the two directions add two dimensions in the same way. Fewer directions are impossible. This proves \(\rho_2(Z)\ge7\).

\smallskip\noindent\emph{The fourth dimension.}
For \(A,R\) write \(B=\{0,a,b\}+\{0,c\}\), \(c=ua+vb\), \(q=c/2\), in the basis \(a,b\) of Lemma~\ref{lem:class-prism}. Taking one point in each column or two in one and one in another gives, up to sign,
\[
              q,\ 3q,\ a\pm q,\ b\pm q,\ a-b\pm q.
\]
Evaluate \(1,x^2,xy,y^2,x^4,x^3y,x^2y^2,xy^3,y^4\) in this order, taking plus signs first. For \(A\), omitting \(x^3y\) gives determinant
\(-24u^2v^2(u^2-1)(v^2-1)(u+v)\ne0\)
by~\eqref{eq:class-nonzero}. For \(R\), \(u=1\), \(v\notin\{0,-1,-2,1\}\). Omitting \(1\) gives
\(-27v^3(v+1)^3(v-1)(v+2)/8\ne0\).
Both identities are checked in \texttt{boundary/verify\_determinants.py}. Thus \(\rho_2(Z)=8\) in both cases.
\end{proof}
\section{Which blocks supply the triples?}\label{sec:finish}

Choose a partition into admissible sextets minimizing the number of deficient blocks. We call \(F,G\) \emph{compatible} if no swap of \(x\in F\setminus G\) and \(y\in G\setminus F\) gives two admissible blocks with at least one having thirteen or more pair sums. The deficient blocks of a minimum are pairwise compatible by Proposition~\ref{prop:class-deficient}. Swaps move occurrences, so different blocks may have identical supports.

With an exceptional block present, compatibility restricts all other deficient blocks to a short list. We then use large factors in pairs. At a fixed point one large space may miss order two, but two have complementary orders summing to four by Lemma~\ref{lem:product-dimension}. This explains the parity condition below. With only prism pencils left, a single four-dimensional factor suffices. Sections~\ref{sec:exchange} and~\ref{sec:prism} prove the two assertions.

\begin{proposition}\label{prop:exceptional-branch}
Let \(b\le h\) admissible deficient sextets be pairwise compatible, with at least one exceptional. The product of their pair spaces with any even number \(m=h-b\) of large quartic spaces survives in the top degree. If \(m=0\), it still survives after replacing one suitably chosen exceptional pair space by its triple space.
\end{proposition}

\begin{proposition}\label{prop:prism-four-dimensional}
Let one of \(h\) quartic spaces have dimension at least four. If each other factor is large or the pair space of a sextet of type \(A\) or \(R\), the product survives in the top degree.
\end{proposition}

\begin{proof}[Proof of Theorem~\ref{thm:boundary}]
Section~\ref{sec:rows} settles the missing vectors on two rows. Proposition~\ref{prop:red-concentrated} and Appendix~\ref{sec:small} leave \eqref{eq:red-strict} at \(p\ge11\). Fix a partition with the fewest deficient sextets, say \(b\), and put \(m=h-b\).

For either \(t=1,2\) in~\eqref{eq:lengths}, we must replace \(L(B)\) by \(L_3(B)\) in \(t\) blocks. Every replacement gives a large space by Lemma~\ref{lem:triples}. If \(b\le t\), replace all deficient blocks and any \(t-b\) others. Lemma~\ref{lem:all-good} applies. If \(b>t\) and the deficient blocks are all \(A,R\), replace any \(t\) of them. Each replacement supplies at least four dimensions, so Proposition~\ref{prop:prism-four-dimensional} applies.

Otherwise reserve an exceptional block. If \(m+t\) is even, replace \(t\) of the other \(b-1\) deficient blocks. If \(m+t\) is odd and \(m>0\), replace one good block and \(t-1\) deficient blocks other than the reserved one. Either way we retain the reserved block, preserve compatibility among the unchanged deficient blocks, and have an even number of large spaces. Apply Proposition~\ref{prop:exceptional-branch}.

The remaining case is \(m=0,\ t=1\), exactly the last assertion of Proposition~\ref{prop:exceptional-branch}. Thus Lemma~\ref{lem:top-coefficient} gives every length in~\eqref{eq:lengths}. Together with~\eqref{eq:holes} this proves the theorem.
\end{proof}
\section{Products with an exceptional block}\label{sec:exchange}

We prove Proposition~\ref{prop:exceptional-branch} by fixing an exceptional sextet and listing its possible neighbors.

\subsection{The finite local calculation}\label{sec:local-calculation}
Normalize one exceptional block to $B=C,D,E$ by one simultaneous affine
transformation of the whole family. Put $M=(1,0)$.
Here a family is a set of pairwise compatible deficient supports
containing $B$, and directions are those of collinear triples.
We use three facts checked by \texttt{exch/certify.py}.
\begin{enumerate}
\item Every $x\notin B$ admits a replacement $B-y+x$ which is admissible
and has at least thirteen sums.
\item Without $A$, a compatible deficient family has a common triple
direction, or each $R$ is horizontal or vertical and every other block
has both directions, or there is no $R$ and exactly three directions occur.
\item With $A$, the seed is $D$ or $E$, and the unique arc support is
$A=(B\setminus\{M\})\cup\{z\}$, where $z=(2,-1)$ or $(-1,2)$, respectively.
Apart from \(B\) and \(A\), either every support is \(B-M+r\) or every support is \(B-y+z\), where signs denote removal and insertion. The lists cannot mix. The \(r\)-blocks have type \(R\) with the indicated triple directions.
\[
\begin{array}{c|c|c|c}
B&r&\text{directions in order}&y\\ \hline
D&(2,1),(3,1),(1,-1)&X,X,Y&(0,0),(1,2)\\
E&(1,2),(-1,0)&Y,X&(1,-1),(2,0)
\end{array}
\]
\end{enumerate}

For compatible \(B,F\) and \(x\in F\setminus B\), symmetric basis exchange gives \(y\in B\setminus F\) with both swapped blocks admissible. Indeed, the circuit in \(B+x\) contains such a \(y\) outside the closure of \(F-x\), since otherwise that closure contains \(x\). Thus \(B-y+x\) has at most twelve sums. The set $B-y$ already
has at least eight, so one of the five new sums repeats an old sum. Hence \(x\in Q(B)=\{a+b-c:a,b,c\in B\text{ distinct}\}\setminus B\).
Outside $Q(B)$, every admissible replacement is therefore good, and
one exists by extending the singleton $x$ to a basis in $B+x$.
The verifier first checks that every seed five-subset has at least
eight pair sums. For each $x\in Q(B)$ it checks all replacements, proving
(1), and retains $x$ precisely when an admissible replacement has at
most twelve sums. Adjoining these retained points gives $V(B)$,
of sizes $18,20,16$ for $C,D,E$.

Enumerate all admissible six-subsets of $V(B)$ with at most twelve sums
compatible with $B$. Assign the necessary incidence signatures
$(|\Sigma_2|,\text{triple count})=(12,0),(12,1),(12,3),(12,2),(11,2)$
for $A,R,C,D,E$. These signatures distinguish the five types among deficient blocks. Testing a larger set of candidates is sufficient, since only deficient blocks enter the argument.
Test every compatibility clique without $A$, adjoining $B$, for (2).
With $A$, test its neighbours against (3) and exclude edges between
the two lists. Repeated supports change none of these tests.
Including the seed, the candidate counts are \(58,48,72\) for \(C,D,E\), respectively. See
\texttt{exch/certify.log}.
The program \texttt{mix/audit.py} independently reproduces them.

The coordinate widths of \(Q(B)\cup B\) are at most six. The program checks width at most four for every tested \(B+x\) and then for \(V(B)\). Thus points and pair-sum equalities in the tested sets are unchanged modulo \(p\ge11\). A two-row cover exists exactly when, for some distinct \(a,b\), \(\det(b-a,c-a)\) takes at most two values as \(c\) varies. Incidence and parallelism use the same determinants. Their differences here have the form \(\det(b-a,c-d)\), of absolute value at most \(2\cdot4^2=32\). We therefore check \(11,13,17,19,23,29,31\) and use \(37\) for all primes greater than \(32\). Only incidence tests are transferred, never quartic ranks.

\subsection{Multiplying the symbols}\label{sec:symbol-products}
Choose a product $F\in S_{4b}$ from the deficient blocks.
It suffices either to attain order exactly $2b$ in one direction or to obtain a nondegenerate pairing
\[
 (f,g)\longmapsto [X^{2h}Y^{2h}]Ffg
 \quad\text{on }S_{2m}\times S_{2m}.
\]
In the first case pair the large spaces. Each has three orders among
$0,\ldots,4$, so two supply complementary orders summing to four.
In the second, divide the large factors into equal groups.
Their product spaces have dimensions at least $m+1$ in $S_{2m}$,
so cannot be orthogonal under a nondegenerate pairing.
This includes $m=0$.

The matrix $(\binom c{L-i+j})_{0\le i,j\le d}$ is invertible when
$0\le L\le c$ and $c+d<p$, with out-of-range entries zero.
Multiplying column $j$ by
$(L+j)!(c+d-L-j)!/c!$ gives evaluations at $s=L+j$ of
$s^{\underline i}(c+d-s)^{\underline{d-i}}$, where underlining denotes
falling factorials. The identity includes zero entries.
They form a basis through degree \(d\), since evaluation at \(0,\ldots,d\) is triangular with diagonal \(i!(c+d-i)!/c!\ne0\).
For independent \(U,V\) this proves nondegeneracy for either form below, up to a nonzero scalar.
\[
\begin{aligned}
 F&=U^\alpha V^\beta(U+V)^c,
 &\alpha+\beta+c&=4b,&\max(\alpha,\beta,c)&\le2b,\\
 F&=U^{2s}V^{2t}(U^2-V^2)^c,
 &s+t+c&=2b,&s,t&\le b.
\end{aligned}
\]
Indeed, reversing the second monomial basis gives the first binomial
matrix with $L=2b-\alpha\in[0,c]$, $d=2m$ and $c+2m\le2h<p$.
In the second case the even and odd indices give blocks with $d=m$ and $d=m-1$, respectively.
After removing signs they have shift $L=b-s\in[0,c]$ and
$c+m\le2h<p$. Omit the empty block when $m=0$.

\begin{proof}[Proof of Proposition~\ref{prop:exceptional-branch}]
Use the coordinates of the local calculation.
Without $A$, choose order two in a common direction if one exists.
For three directions without $R$, choose the split exceptional
symbols. Each direction has multiplicity at most $2b$.
In the horizontal and vertical case choose a majority \(R\) direction, breaking ties arbitrarily. Take order zero on the minority \(R\) blocks, four on the same number of majority \(R\) blocks, and two elsewhere.

\emph{The \(r\)-list with \(A\).} Let \(a,l,r_x,r_y\) count arc, seed,
horizontal and vertical blocks. Seeds supply $X^2Y^2$.
For $D$, arcs supply $Y^2(2X-Y)^2$. If
$r_y\le r_x\le r_y+a$, the $R$ fourth powers give
$X^{2l+4r_x}Y^{2l+2a+4r_y}(2X-Y)^{2a}$, whose exponents are at most $2b$.
If \(r_y>r_x\), use order zero at \(Y\) on the horizontal blocks, four on \(r_x\) vertical blocks and two elsewhere.
If \(r_x>r_y+a\), use order zero at \(X\) on arcs and vertical blocks, four on \(r_y+a\) horizontal blocks and two elsewhere.

For $E$, arcs supply $(X^2-Y^2)^2$.
When $|r_x-r_y|\le a$, use the parity test with
$(s,t,c)=(l+2r_x,l+2r_y,2a)$.
Otherwise use order zero at the majority direction on arcs and the minority, four on \(a+\min(r_x,r_y)\) majority blocks and two elsewhere.

\emph{The \(y\)-list with \(A\).} Put \(U=Y,V=2X-Y\) at seed \(D\), and \(U=X-Y,V=X+Y\) at seed \(E\). Write \(B_y=B-y+z\). In the table each support supplies the indicated form up to scalar.
\[
\begin{array}{c|ccc}
 &U^2V^2&U^2(V^2-U^2)/4&(V^2-U^2)^2/16\\ \hline
D&A&D,\ D_{(0,0)}&D_{(1,2)}\\
E&A&E_{(1,-1)},\ E_{(2,0)}&E
\end{array}
\]
Each contributes at most one to each of \(s,t\), so the parity test applies.

The certificates \texttt{DA, D0, D1, D2, EA, E1, E2, E0} in \texttt{lead/certificates.py} give these eight forms in table order. Integer weights on ordered pair sums annihilate moments through degree three and give fourth moment \(24F\), valid for \(p\ge11\). The \(R\) choices follow from~\eqref{eq:class-exceptional}. This proves the first assertion.

\smallskip\noindent\emph{One triple and no good blocks.}
To prove the last assertion, take \(m=0\). It suffices to retain one suitable symbol. For \(C,D,E\) as in~\eqref{eq:class-exceptional}, the triple sums contain the grid \(\{0,1,2\}^2\) translated by \((1,1),(1,1),(1,0)\), respectively. Second differences in both coordinates give \(X^2Y^2\). The grids can also be checked by \texttt{boundary/check\_assembly\_memberships.py}. If \(E\) occurs, choose it. Its entire pair space is preserved and the argument above applies.

Suppose there is no \(A\) or \(E\). Choose any exceptional block. For \(C\) we can use the grid in any two of its three triple directions by permuting the vertices of the triangle. For \(D\) the grid uses both directions. Thus in the common-direction and horizontal/vertical cases of Section~\ref{sec:local-calculation} the chosen block still supplies order two in the required direction. If three directions occur without \(R\), the grid and the other split symbols give \(X^\alpha Y^\beta(X+Y)^c\) in suitable coordinates with each exponent at most \(2h\). Its central coefficient \(\binom{c}{2h-\alpha}\) is nonzero.

Finally suppose \(A\) occurs but \(E\) does not. Choose the \(D\) seed of item~(3) in Section~\ref{sec:local-calculation}. For the \(r\)-list the preceding calculation uses exactly the grid symbol for that seed. For the \(y\)-list, replacing \((1,2)\) by \((2,-1)\) gives the image of \(E\) under \((x,y)\mapsto(2-x-y,y)\), excluded here. The grid, the form \(XY^2(X-Y)\) for \(D_{(0,0)}\) in the table, and the arc symbol \(Y^2(2X-Y)^2\) all supply order two at \(Y\).
\end{proof}
\section{Products of prism pencils}\label{sec:prism}

We group the factors to reach order \(2h\) while keeping each reduced degree below \(p\) for Lemma~\ref{lem:generic-orders}. Dehomogenize with \(t=X/Y\). The \emph{ratio field} of a pencil \(\langle f,g\rangle\) is \(K(f/g)\subset K(t)\). Its index is the degree of the reduced rational map, four for \(A\) and two for \(R\).
An $R$ factor is $U^2W$, where $W=\langle U^2,V^2\rangle$.
The next lemma bounds the dimension gained on multiplying by a pencil. Coincident arc pencils require a ramification argument.

\begin{lemma}\label{lem:prism-field-growth}\label{lem:prism-pair-growth}
For a pencil $Q=\langle f,g\rangle$, with ratio $z=f/g$, and a
nonzero finite-dimensional space $U$ of forms of one fixed degree,
\[
 \dim QU-\dim U\ge\dim_{K(z)}K(z)U.
\]
A $d$-dimensional quartic space has rank at least $d-1$ over an
$A$ ratio field. A four-dimensional one has rank at least two over
an $R$ ratio field. Two distinct $A$ pencils have product dimension
four, with gains at least two under further $A$ multiplication.
The same holds under further $A/R$ multiplication starting with
two different $R$ quadratic pencils, or an $A,R$ pair whose $A$
ratio lies outside the $R$ field. A product of $l$ basepoint-free quadratic pencils,
not all equal, has dimension at least $2l$.
\end{lemma}
\begin{proof}
For $U_j=\sum_{i=0}^jz^iU$, multiplication by $z$ makes the dimension
increments nonincreasing, whereas $\dim U_j\ge(j+1)r$ for
$r=\dim_{K(z)}K(z)U$, by multiplying $r$ independent elements over $K(z)$ by $1,z,\ldots,z^j$.
Thus $(j+1)r\le\dim U+j(\dim U_1-\dim U)$, proving the inequality.
The five quartic monomials have rank four over an $A$ field.
Extending a basis proves the first rank bound.
For an $R$ field $K(t^2)$, a rank-one quartic space satisfies
$g(-t)f(t)=f(-t)g(t)$. Projection to even polynomials is injective
if $f$ has an even part. Otherwise every member is odd.
Its dimension is therefore at most three.

Equal ratio fields of coprime pencils of equal degree imply equal
pencils, since their ratios differ fractionally linearly.
Distinct fields of equal index cannot contain one another, and
an index-four field cannot contain an index-two field.
Thus in each stated product at least one initial ratio remains
outside each new factor's field, giving rank at least two.
Multiplication preserves these ranks after taking a fixed nonzero
member of the other factors. The quadratic assertion follows identically.
\end{proof}

\begin{lemma}\label{lem:prism-ramification}
Every $A$ pencil has six ramification points, each with orders $\{0,2\}$.
\end{lemma}
\begin{proof}
The pencil is basepoint-free of degree four by Lemma~\ref{lem:class-prism}.
Its local degree at a point is the order of the unique pencil member
vanishing there. We exclude triple roots.
Put $s=uv(u+v)$ and $\kappa=u^2+uv+v^2-1$. The arc condition
\eqref{eq:class-nonzero} gives
\[
s^2(s^2-\kappa^2)
=u^2v^2(u+v)^2(u^2-1)(v^2-1)((u+v)^2-1)\ne0.
\]
Write $F=\lambda\Phi+2\nu\Psi=aX^4+4bX^3Y+6cX^2Y^2+4dXY^3+eY^4$.
If $F$ has a triple root, substitution of $F=(rX+tY)^3(mX+nY)$ gives
\[
I:=ae-4bd+3c^2=0,\qquad J:=ace+2bcd-ad^2-b^2e-c^3=0.
\]
For the generators
\eqref{eq:class-prism-forms}, direct expansion gives $I=3sq$, $J=-sC$, where
\[
\begin{aligned}
q&=s\lambda^2-2\kappa\lambda\nu+s\nu^2,\\
C&=s\kappa\lambda^3-3s^2\lambda^2\nu
   +3s\kappa\lambda\nu^2+(s^2-2\kappa^2)\nu^3.
\end{aligned}
\]
These forms have no common projective zero, since
\[
sC-[\kappa s\lambda+(2\kappa^2-3s^2)\nu]q
=4(\kappa^2-s^2)\nu^2(\kappa\lambda-s\nu).
\]
Indeed, $q=C=0$ first forces $\nu\ne0$, then
$\kappa\lambda=s\nu$, and hence
$0=\kappa^2q=s\nu^2(s^2-\kappa^2)\ne0$.
Thus no nonzero pencil member has a triple root. The file \texttt{lead/invariants.py} checks the identities coefficientwise.

Since $4<p$, the ratio is separable. In suitable source and target charts its derivative has
order $e-1$ at a point of local degree $e\le2$.
Hence every zero of its Wronskian
$\mathcal W=(\Phi_X\Psi_Y-\Phi_Y\Psi_X)/4$ is simple.
This nonzero homogeneous sextic therefore has six distinct projective
zeros, each giving orders $\{0,2\}$.
\end{proof}

\begin{proof}[Proof of Proposition~\ref{prop:prism-four-dimensional}]
Fix a four-dimensional subspace \(P\) of the distinguished factor. Write \(m\) for the number of large factors including \(P\), \(l\) for the number of \(R\) factors and \(s=\lfloor h/2\rfloor\). A group of factors of product dimension \(d\) supplies orders \(0,\ldots,d-1\) at a common generic point provided its degree falls below \(p\) after we remove the fixed \(R\) squares (Lemma~\ref{lem:generic-orders}). These squares are restored in the final product. It suffices that the group maxima sum to at least \(2h\).

Adding a large factor gains at least two dimensions by Lemma~\ref{lem:product-dimension}. By Lemma~\ref{lem:prism-field-growth}, adding \(A\) gains at least two in a group containing a large factor, and at least three in the group of \(P\). Adding \(R\) gains at least two in the group of \(P\). Indeed, multiplying a fixed subspace by a nonzero form preserves its rank over each ratio field.

Take two groups of sizes \(a,b\), putting \(P\) in the first. The table gives lower bounds on their maximum orders. If \(a+b=h-1\) the singleton contributes at least one. Set \(j=\lfloor(h-l)/2\rfloor\). A mixed pair here means an \(A\) ratio outside an \(R\) field.
\[
\begin{array}{@{}lcccl@{}}
\text{Case}& a&b&\text{Order bounds}&\text{Second group contains}\\ \hline
m\ge2,\ l=0&s&s&2a+1,\ 2b&\text{another large factor}\\
m\ge2,\ l>0&l+j&h-l-j&2a+1,\ 2b&\text{another large factor, no }R\\
m=1&s&h-s&2a+1,\ 2b-1&\text{mixed pair or distinct }R\text{ pencils }W\\
m=1,\ l=0&s&s&3a,\ 2b-1&\text{two distinct }A\text{ pencils}
\end{array}
\]
Use a row only when the indicated factors exist. Each pair in the last two rows starts at dimension four and gains at least two per additional factor by Lemma~\ref{lem:prism-field-growth}. In row two, \(h-l\ge m\ge2\) gives \(j\ge1\). Since \(l\ge1\), the reduced degrees satisfy \(2l+4j,4\lceil(h-l)/2\rceil\le2h\). In row three the second group contains an \(R\) square, reducing a possible degree \(p+1\) to \(p-1\). The other degrees are at most \(4s<p\). Since \(s\ge2\), all indicated groups fit and the maxima sum to at least \(2h\).

In the remaining cases only \(P\) is large. If all other factors are identical \(A\) pencils, use a ramification point.
The four-dimensional space $P$ misses at most one quartic order,
so supplies two or four. The $h-1$ pencils supply the complementary
even order by choosing zero or two in each.

Otherwise some factor is $R$, all quadratic pencils are
$W=\langle X^2,Y^2\rangle$, and every $A$ ratio belongs to $K((X/Y)^2)$.
The involution $X\mapsto-X$ scales both coprime generators equally.
The scalar cannot be $-1$, since odd quartics share $XY$.
Thus both quartics are even. At either axis their positive pencil
order is even, making it a ramification point. The preceding lemma
therefore supplies exactly order two.
Each $R$ divisor $U^2$ belongs to $W$, whose only square directions are the axes.
Choose $X=0$ where some $R$ divisor is $X^2$.
Every prism supplies two, and that $R$ factor also supplies four.
Use order two on $P$ if available. Otherwise its four orders include
zero, so use that and raise the chosen $R$ order to four.
\end{proof}
\section*{Concluding remarks}
Let \(S\) have \(4p-4-t\) terms in \(\Fp^2\) and no \(p\)-term zero sum. How much of the four-point conclusion survives when \(t>0\)? Write \(e\) for the number of occurrences outside the four most frequent points. Is \(e\le t\) for every prime and every deficit, without any multiplicity or line hypothesis? This would recover Property D at \(t=0\) and bound the loss by one term for each term removed. The examples in Corollary~\ref{cor:height} attain equality at \(t=p-1\).

Primality matters. In \(C_{15}^2\), take three copies of each of \(0,1,5,6,10,11\) on the bottom row and fourteen copies each of \(0,1\) on the row above. Here \(t=10\) and \(e=12\). A zero sum of length fifteen would lie in a single row. The top row forces a nonzero abscissa. In the bottom row the three omitted terms would have to sum to \(4\) modulo five, although each is \(0\) or \(1\).

\section*{AI statement}
AI models assisted with the proof and exposition. GPT-6.2 Astra developed the quartic interpolation argument, and Claude Fable 5.2 checked it algebraically and over small prime fields. The author takes full responsibility for all mathematical results and the contents of this manuscript.
\appendix
\section{The outer lengths}\label{sec:endpoint}

\begin{proposition}\label{prop:endpoint}
If \(S\) satisfies the hypotheses of Theorem~\ref{thm:coverage} with \(N=6h+1\), then \(\Sigma_{2h}(S)=\Fp^2\).
\end{proposition}

Here we need exactly two selections per block. The extra occurrence can change the partition, or enlarge the space contributed by one block. By Proposition~\ref{prop:red-concentrated} and Appendix~\ref{sec:small} assume \(p\ge11\) and~\eqref{eq:red-strict}. Minimize the number \(n\) of deficient sextets over all partitions into \(h\) admissible sextets and one spare, which exist by Lemma~\ref{lem:red-partition}. For \(n=0\), Lemma~\ref{lem:all-good} suffices.

\begin{lemma}[Repair]\label{lem:repair}
If \(B\) is an admissible deficient sextet and \(x\notin B\), some deletion from \(B\cup\{x\}\) gives a good admissible sextet.
\end{lemma}
\begin{proof}
If the seven-set contains an exceptional sextet $B_0$, write it as
$B_0\cup\{x_0\}$ and normalize $B_0$ to $C,D$ or $E$.
Item~(1) of Section~\ref{sec:local-calculation} gives an admissible
deletion with at least thirteen pair sums, hence good.
Otherwise every admissible deficient deletion is $A$ or $R$.
Write $B=\bigcup_{i=1}^3\{t_i,t_i+v\}$. The projections $\bar t_i$
modulo $v$ are distinct. The three collisions are precisely the column parallelograms, since a triple collision would give central symmetry, contrary to quadratic rank six. Thus each five-subset has exactly one parallelogram.

A second prism completion must pair the unmatched endpoint along an
edge of that parallelogram. In direction $v$ we need $x=t_i-v$ or $t_i+2v$. Its projection fixes $i$, allowing at most one deletion. For a transverse completion, let $k$ be the unmatched
column and $i,j$ the surviving columns. Then
$x=t_k+ev\pm(t_j-t_i)$, where $e=0,1$, or equivalently
$x=t_1+t_2+t_3-2t_r+ev$ with $r$ a surviving column.
Projection fixes $r$, then $e$ is determined. Either other column can be unmatched, allowing at most two deletions.
No five-subset of $A$ has a two-row cover. In $R$ only removing the singleton off its two larger parallel rows gives one. Thus at most five of seven deletions,
including $B$, are deficient or inadmissible.
\end{proof}

Let \(n>0\). Every deficient block contains the label of the spare, since otherwise Lemma~\ref{lem:repair} improves the minimum. Counting this label with the spare gives \(n+1\le h\), so some good block omits it. Adjoin the spare to such a block, obtaining a seven-set \(P\). With \(L(P)=\sum_{u\in P}L_2(P-u)\subseteq L_2(P)\), the space \(L(P)\) is large.

\begin{lemma}\label{lem:admissible-deletion-choice}
For $n>0$, $P$ has at most one inadmissible deletion, and for every
deficient $B$ some $x\in P\setminus B$ gives an admissible $P-x$.
\end{lemma}
\begin{proof}
Five collinear labels in $P$ would leave two labels on distinct
parallel rows, since $P$ contains an admissible sextet. Delete a label
on that line outside $B$, which has at most three there. The resulting
four-collinear sextet is good. Repairing $B$ with the new spare improves
the minimum. Thus five collinear labels are impossible.
Two inadmissible deletions would share five noncollinear labels.
Their two-row covers must coincide, since different directions
intersect in at most four points. They would cover $P$, a contradiction.
If $B\subset P$, its omitted label works. Otherwise $|P\setminus B|\ge2$.
\end{proof}

\smallskip\noindent\emph{A minimum containing an exception.}
If a minimum contains an exceptional \(B\), choose $x$ by Lemma~\ref{lem:admissible-deletion-choice}. The block $T=P-x$ must be deficient, since otherwise
repairing $B$ improves the minimum. The new partition has $n+1$ deficient blocks and spare $x$ outside both $B$ and $T$. Its deficient blocks are still pairwise compatible. A swap producing two good blocks lowers the count to $n-1$. A swap producing exactly one returns to $n$, leaving a deficient block omitting $x$
(either $B$ or $T$ is untouched, or they were swapped together). Repair
then lowers the count again. Use the original partition if \(h-n\) is even, the new one otherwise. In both cases \(B\) remains and Proposition~\ref{prop:exceptional-branch} gives the required coefficient.

\subsection*{Two facts for the prism case}
\begin{lemma}\label{lem:prism-good-central}
At any fixed point, $m\ge2$ large factors supply total order $2m$.
\end{lemma}
\begin{proof}
Each order set has at least three members of \(\{0,\ldots,4\}\). Two sets reach four by reflection, so it remains to reach six with three sets omitting two. Restrict each to three of \(\{0,1,3,4\}\). If two omit three, use \(1+1+4\) in some order. If exactly one does, use \(0+3+3\). Otherwise use \(0+3+3\) when zero occurs and \(1+1+4\) when it does not.
\end{proof}

\begin{lemma}\label{lem:class-completions}
Two distinct $A/R$ prisms sharing five labels, one of type $A$, span four quartic dimensions unless their completions use opposite displacements along one parallelogram edge. In that case they either still span four, or are distinct pencils sharing $U^2V^2$ with $U,V$ independent.
\end{lemma}
\begin{proof}
Call the arc prism \(B\) and the other prism \(B'\). By Lemma~\ref{lem:repair}, the five common labels contain a unique parallelogram. Each completion pairs the remaining label along an edge. Orient the displacement \(c\) towards the new label of \(B\). We use~\eqref{eq:class-nonzero} only for \(B\). The forms in~\eqref{eq:class-prism-forms} belong to the pair space also for \(B'\), by the interpolation identities in Lemma~\ref{lem:class-prism}.

For different edges, orient both from a common corner and denote the unmatched label by \(a\). Then \(B=\{0,a,b\}+\{0,c\}\), \(B'=\{0,a,c\}+\{0,b\}\). Substitute \((u,v,X,Y)\mapsto(-u/v,1/v,X,uX+vY)\) in~\eqref{eq:class-prism-forms}. The four-row minor deleting \(X^4\) is
\(72u^2(u-1)(u+v)(v^2-1)^2(u+v-1)^2\ne0\).

For opposite completions write \(B=\{0,a,b\}+\{0,c\}\) and replace \(b\) by \(b'=b-c\) for \(B'\). Thus \(u'=u/(1-v)\), \(v'=v/(1-v)\) and \(Y'=(1-v)Y-uX\). The minor deleting \(X^2Y^2\) is \(-72u^2v^3(u+1)^2(u+v)^2(2u+v)(u+v-1)/(v-1)\).
Only \(2u+v\) can vanish. If \(v=-2u\), then \(v'=-2u'\). For \(u'=1\) or \(-1\) the within-column sum \(b'+(b'+c)\) equals \(0+a\) or \(c+(a+c)\), respectively. This overlap with a cross-column sum leaves at most eleven sums, a contradiction.

Now \(\Phi+2u\Psi=12u^2(u^2-1)X^2(Y-X/2)^2\). The same identity holds for \(B'\), with \(u'\ne0,\pm1\) and \(Y'-X/2=(1+2u)(Y-X/2)\). Thus both pencils contain the same nonzero form up to scale. They are distinct since the minor on rows \(1,2,4\) and columns \(1,2,3\) is \(-72u^5(u-1)(u+1)^2\ne0\).
The files \texttt{prior/opening/boundaries/check.py} and \texttt{prior/second/identities.py} check the different-edge and opposite-edge identities, respectively.

\end{proof}

\begin{proof}[Completion of Proposition~\ref{prop:endpoint}]
It remains to treat \(n>0\) when every minimum avoids \(C,D,E\). Fix \(P\) as above and put \(m=h-n\).
For any remaining deficient $B$ and $x\in P\setminus B$, an
admissible $P-x$ must be $A/R$.
Indeed repairing $B+x$ would otherwise either lower $n$ or produce
a minimum containing an exception. This rule holds at every new minimum. We first place an arc in the seven-set if possible. With only $R$ prisms left, we distinguish whether at least two factors are large.

\emph{A minimum with an arc.} If a minimum contains an $A$ block $B$, we may arrange $B\subset P$. Indeed, otherwise choose $x\in P\setminus B$ with $P-x$ admissible by
Lemma~\ref{lem:admissible-deletion-choice}, then repair $B+x$.
The new minimum has seven-set $B+x$ containing $B$, and $P-x$ replaces $B$ among the deficient sextets.
All deletions of this seven-set are admissible, since five arc
points cannot lie on two parallel lines.
If $\dim L(P)\ge4$, Proposition~\ref{prop:prism-four-dimensional} finishes.
Otherwise $\dim L(P)\le3$. Write $B=\bigcup_i\{t_i,t_i+v\}$ and $P=B\cup\{x\}$.
For any other $A/R$ deletion $B'$, we have $L(B)+L(B')\subseteq L(P)$.
Lemma~\ref{lem:class-completions} forces opposite completions along
one edge of the shared five-set's unique parallelogram.
Its unmatched endpoint completes to $B$ along $v$, so
$x=t_i-v$ or $x=t_i+2v$. Projection modulo $v$ fixes $i$,
and these candidates differ by $3v\ne0$. Thus at most one further
$A/R$ deletion exists.

If $B$ is its only $A/R$ deletion, the rule forces every remaining
deficient block to equal $B$.
At a ramification point they supply $2n$. For $m=1$, $P$ supplies two
because $L(B)\subseteq L(P)$. Lemma~\ref{lem:prism-good-central}
supplies $2m$ if $m\ge2$.
This includes $n=1$.

Otherwise let $B'$ be the unique other $A/R$ deletion.
By Lemma~\ref{lem:class-completions}, their distinct pencils share
$U^2V^2$, with $U,V$ independent.
Write $B=J_0\cup\{x_0\}$, $B'=J_0\cup\{y_0\}$ and
$P=J_0\cup\{x_0,y_0\}$, retaining $B$ of type $A$.
The rule puts every label of $J_0$ in every remaining deficient block.
If one is $J_0\cup\{z_0\}$ with $z_0\notin\{x_0,y_0\}$, exchange its $z_0$
with $y_0$ in $P$. The new seven-set $J_0\cup\{x_0,z_0\}$ retains the
type $A$ sextet $B$ and the $A/R$ prism $J_0\cup\{z_0\}$. Since $x_0,y_0$ are opposite completions along one
parallelogram edge, $z_0$ uses the other edge. Lemma~\ref{lem:class-completions}
gives four quartic dimensions. The exchanged sextet is $B'$ and all others are unchanged, so Proposition~\ref{prop:prism-four-dimensional}
applies.
Otherwise all deficient factors supply $U^2V^2$.
At $U=0$, use the same form on $P$ when $m=1$, or Lemma~\ref{lem:prism-good-central} when $m\ge2$.

\emph{Only type $R$.} If no minimum contains $A$, all deficient factors
are $U_i^2W_i$. To reach order $2n$ when all $W_i$ coincide, use either square axis. When all $U_i$ are proportional, use their zero. For $n=2$ with distinct divisors,
use orders four and zero at the first zero.
For $n\ge3$ in the remaining case, remove an index $i$ leaving two different $W_j$.
The residual quadratic product $\prod_{j\ne i}W_j$ has dimension
at least $2(n-1)$ in degree $2(n-1)$, so misses at most one order
in $[0,2(n-1)]$ at any fixed point.
At $U_i=0$, let $c\le n-2$ count proportional remaining divisors, contributing $2c$ from their fixed squares.
Choosing order two or four on the removed $R$ factor requires,
respectively, residual quadratic orders
$2(n-1)-2c$ or $2(n-1)-2c-2$.
Both orders are in range, so one works. If \(m\ge2\), Lemma~\ref{lem:prism-good-central} finishes the proof.

\emph{One large factor.} Let $m=1$, $n=h-1$, and $F=\prod U_i^2$.
If the divisors differ but all $W_i$ coincide, let $a,b>0$ count
the two square directions. The prism product contains monomials
of every even $X$-exponent from $2a$ to $2a+2n$,
including $2h-4,2h-2,2h$. Since $\dim L(P)\ge3$,
some even quartic coefficient is nonzero and pairs to the top.

If both divisors and quadratic pencils vary, put $Q=\prod W_i$.
Since $2n=p-3$, the quadratic growth bound gives
$\operatorname{codim}_{S_{p-3}}Q\le1$.
Multiplication by $F$ injects $S_4$ into degree $p+1$ of
$R=K[X,Y]/(X^p,Y^p)$. Indeed, a kernel element satisfies
$FG=X^pL+Y^pM$ with $L,M$ linear. At two distinct doubled
roots $[x_i:y_i]$ of $F$, both derivatives of $FG$ vanish, so
\[
 \begin{pmatrix}x_1^p&y_1^p\\x_2^p&y_2^p\end{pmatrix}
 \begin{pmatrix}L_X&L_Y\\M_X&M_Y\end{pmatrix}=0.
\]
The first determinant is $(x_1y_2-x_2y_1)^p\ne0$.
Thus all four derivatives vanish, $L=M=0$, and then $G=0$.
The top-coefficient pairing $R_{p-3}\times R_{p+1}\to K$
is perfect by complementary monomials, and $R_{p-3}=S_{p-3}$.
Hence the annihilator of $Q$ in $R_{p+1}$ has dimension at most
one. It cannot contain the image $FL(P)$, whose dimension is at
least three by injectivity. Some product in $FQL(P)$ therefore
has nonzero top coefficient, as required.

Finally all divisors coincide. Choose a remaining $R$ prism $B$.
If $B\subset P$, every factor supplies
two at that direction. Otherwise choose $x\in P\setminus B$
with $P-x$ admissible and repair $B+x$.
The new minimum has seven-set $B+x$ and new deficient block $P-x$,
necessarily $R$. The other \(n-1\ge1\) prisms retain their divisor. A different divisor reduces to the preceding cases. Otherwise all factors supply order two.
\end{proof}

\begin{samepage}\subsection*{Sharpness}
For \(p\ge5\), the following two-row examples have \(N=6h+1\). Each tuple gives the multiplicities at successive abscissas \(0,1,\ldots\).
\begin{center}
\begin{tabular}{@{}llll@{}}\toprule
Relaxed bound & Row \(y=0\) & Row \(y=1\) & Missed target at length \(k\)\\ \midrule
\(3h-1\) outside a line & \((h,h,h,2)\) & \((h,h,h-1)\) & \((h-1,2h),\quad k=2h\)\\
Height \(h+1\) & \((h,h,h,1)\) & \((h+1,h,h-1)\) & \((h-2,2h),\quad k=2h\)\\
Selection length \(2h-1\) & \((h,h,h,1)\) & \((h,h,h)\) & \((0,2h),\quad k=2h-1\)\\\bottomrule
\end{tabular}
\end{center}
\end{samepage}
In the first two examples ordinate \(2h\) forces every summand into the top row. Its total abscissa is \(3h-2\), and the omitted abscissas have sum at most \(2h-2\) and \(2h-1\), respectively. In the last example ordinate \(2h\) is impossible, and complementation gives failure at \(N-2h+1\). At \(p=3\) the line bound is automatic and seven distinct points miss targets at length one.
\section{The small primes}\label{sec:small}
At length \(6h\) we check Theorem~\ref{thm:boundary} through \(k=3h\) by complementation. At \(6h+1\) only \(k=2h\) is needed.

\smallskip\noindent\emph{The prime three.}
The complement of a six-set is a line or an affine triangle. A line leaves two parallel rows. For a triangle put the complement at \(00,10,01\), writing \(ab=(a,b)\). The triples below give the nine targets in lexicographic order.
\[
 \begin{array}{ccc}
 02+11+20&02+11+21&02+11+22\\
 02+20+21&02+20+22&02+21+22\\
 11+20+22&11+21+22&02+11+12
 \end{array}
\]
For a seven-set and any target \(t\), deleting two points from the plane leaves at least one of the four pairs of the involution \(x\mapsto t-x\).

\smallskip\noindent\emph{Exhaustive searches at five and seven.}
Affine changes preserve coverage since \(\Sigma_k(MS+v)=M\Sigma_k(S)+kv\). For \(N=6h,6h+1\) the line cap is \(N-3h\). We use the following normalizations.

At \(p=5\) place as many doubled labels as possible in the frame \(0,e_1,e_2\). Include all doubles if there are at most two, or three noncollinear doubles if available. Otherwise there are exactly three collinear doubles by the line cap. Put two at \(0,e_1\), try all other axial positions for the third, and put an off-axis singleton at \(e_2\). Enumerate all remaining disjoint choices of doubles and singletons.

At \(p=7\) enumerate the profiles \(n_1+2n_2+3n_3=N\), with \(n_i\) labels of multiplicity \(i\). Put two heaviest labels at \(0,e_1\) and a heaviest off-axis label at \(e_2\). This is possible since any noncollinear triple is an affine frame. Enumerate in decreasing multiplicity, breaking ties by increasing \(x+7y\). All labels heavier than \(e_2\) are axial, and \(e_2\) precedes every other off-axis label of its weight.

Start with \(D_0=\{0\}\) and \(D_j=\varnothing\) for \(j>0\). For each \(a\), update \(D_j\gets D_j\cup(a+D_{j-1})\) in descending order of \(j\) to prevent reuse. Reject line excess and prune full layers using padding. At \(6h\) test nonfull leaves for a two-row cover. Counts are visits, possibly repeating affine classes.
\begin{center}
\begin{tabular}{@{}ccccc@{}}
\toprule
\(p\) & \(N\) & Lengths tested & Nonfull & Off two rows and nonfull\\
\midrule
5 & 12 & \(5,6\) & \(105,0\) & \(0,0\)\\
7 & 18 & \(7,8,9\) & \(471,0,105\) & \(0,0,0\)\\
5 & 13 & \(4,5,6\) & \(0,0,0\) & \(0,0,0\)\\
7 & 19 & \(6,7,8,9\) & \(0,0,0,0\) & \(0,0,0,0\)\\
\bottomrule
\end{tabular}
\end{center}

The programs and recorded outputs are available at \href{https://github.com/michaeliu4/property-d-verification/tree/b43d3fb2e334c3cc76051ad25069b6119d610da5}{\nolinkurl{github.com/michaeliu4/property-d-verification}} under the tag \texttt{arxiv-v2-boundary}.
\section{Sequences of height two}\label{sec:two}
\begin{theorem}\label{thm:height-two}
Let $p\ge5$ be prime and $S$ have $N$ terms in $\mathbb F_p^2$
and height at most two. Without line restrictions,
$\Sigma_k(S)=\mathbb F_p^2$ throughout $[p,N-p]$ if $N\ge3p-1$,
and throughout $[p-1,N-p+1]$ if $N\ge3p+1$.
Both thresholds are sharp.
\end{theorem}
\begin{proof}
For a row \(D\) of length \(a\), let \(q=\min(k,a-k)\ge2\). Deal into \(q\) classes of distinct entries, take one from each and complement if necessary. Then~\eqref{eq:red-cd} gives \(|\Sigma_k(D)|\ge\min(p,1+a-q)\).
If \(a\ge3h\), every length in \([2,a-2]\) gives \(\Fp\). The bound suffices for \(q\le h\), and for \(q\ge h\) use \(h\) triples as in Section~\ref{sec:rows} and pad.

By padding and complementation we need only \(N=6h+2,\ 2h+1\le k\le3h+1\) for the first assertion, then \(N=6h+4,\ k=2h\) for the second. Theorem~\ref{thm:coverage} applies unless some row \(A\), placed at zero, has \(a>N-3h\) terms. Since \(a\le4h+2\), at least \(2h\) terms remain outside.

At \(p=5\) this requires \(N=14\) and \(a\in\{9,10\}\), so \(A\) has full support and covers counts one to seven. The sets \(\{0,w_i\}\) for any four outside ordinates sum to \(\F_5\) by~\eqref{eq:red-cd}, leaving one to seven terms on \(A\).

For \(p\ge7\), seek one pair of unequal outside ordinates in the first case and two disjoint such pairs in the second. If found, extend them to \(2h\) outside terms. A pair \(u,v\) offers \(\{0,u,v\}\), a singleton \(w\) offers \(\{0,w\}\). By~\eqref{eq:red-cd} every ordinate occurs, leaving between two and \(k\le a-2\) choices on \(A\).

Otherwise all outside terms lie on one row \(B\), with at most one outlier in the second case. Indeed, removing an unequal pair leaves a single ordinate matching one deleted ordinate, or two disjoint pairs would exist. Use the same rule with one pair if available. Once the ordinate is fixed we may vary the \(b\) chosen terms on \(B\) freely.

Only zero or one choice on \(A\) needs attention. Zero requires \(k=b=2h\) with no outlier, so \(|B|\ge2h+2\) and the scalar bound gives all abscissas on \(B\). One choice suffices if \(A\) has full support. Otherwise \(a\le4h\), so \(|B|\ge2h+2\) and \(2h-2\le b\le2h\). The bound gives at least \(b+1\) abscissas on \(B\), and three on \(A\) suffice by~\eqref{eq:red-cd}.

For sharpness double every point on \(y=0\). Adding \(p-2\) distinct points on \(y=1\) gives length \(3p-2\) and misses ordinate \(p-1\) at length \(p\). Instead put two copies at \(0,\ldots,h-1\) and one at \(h\) on \(y=1\). This gives length \(3p\). At length \(p-1\), ordinate \(p-1\) requires omitting one term of this row, giving only \(h^2-\{0,\ldots,h\}\).
\end{proof}

\end{document}